\documentclass[oneside]{amsart}

\usepackage{setspace} 
\usepackage[backend=biber, style=alphabetic, sorting=nyt, maxalphanames=99, minalphanames=99, maxbibnames=99]{biblatex}

\usepackage{amsmath}
\usepackage{extarrows}
\usepackage{amsthm}
\usepackage[scr=euler]{mathalpha}
\usepackage{amssymb}
\usepackage[inline]{enumitem}
\usepackage{tikz}
\usepackage{tikz-cd}
\usepackage[centertableaux]{ytableau}
\usepackage{mathtools}
\usepackage{xcolor}
\usepackage{import}
\usepackage{graphicx}
\usepackage{placeins}
\usepackage{braket}
\usepackage{bm}
\usepackage[a4paper, portrait]{geometry}

\usepackage[colorlinks=true, linkcolor=black, citecolor=black,  urlcolor=black ]{hyperref}

\usepackage{cleveref}

\allowdisplaybreaks
\ytableausetup{boxsize=0.6em}

\newtheorem{theorem}{Theorem}[section]
\newtheorem{lemma}[theorem]{Lemma}
\newtheorem{corollary}[theorem]{Corollary}
\newtheorem{proposition}[theorem]{Proposition}

\theoremstyle{definition}
\newtheorem{definition}[theorem]{Definition}

\newtheorem{remark}[theorem]{Remark}
\newtheorem{example}[theorem]{Example}
\newtheorem{algorithm}[theorem]{Algorithm}

\newtheorem{conjecture}[theorem]{Conjecture}

\crefname{lemma}{lemma}{lemmas}
\Crefname{lemma}{Lemma}{Lemmas}
\crefname{corollary}{corollary}{corollaries}
\Crefname{corollary}{Corollary}{Corollaries}
\crefname{proposition}{proposition}{propositions}
\Crefname{proposition}{Proposition}{Propositions}
\crefname{conjecture}{conjecture}{conjectures}
\Crefname{conjecture}{Conjecture}{Conjectures}
\crefname{definition}{definition}{definitions}
\Crefname{definition}{Definition}{Definitions}
\crefname{notation}{notation}{notations}
\Crefname{notation}{Notation}{Notations}
\crefname{remark}{remark}{remarks}
\Crefname{remark}{Remark}{Remarks}
\crefname{example}{example}{examples}
\Crefname{example}{Example}{Examples}
\crefname{algorithm}{algorithm}{algorithms}
\Crefname{algorithm}{Algorithm}{Algorithms}
\crefname{question}{question}{questions}
\Crefname{question}{Question}{Questions}

\newcommand{\fr}{\mathfrak}
\newcommand{\qc}{\chi_q}

\newcommand{\qtgl}{\mathcal{E}}
\newcommand{\pBorel}{\mathcal{B}^\perp}
\newcommand{\OBorel}{\mathcal{O}_{\pBorel}}
\newcommand{\Ofin}{\mathcal{O}^\mathrm{fin}_{\pBorel}}
\newcommand{\OZfin}{\mathcal{O}^{\mathrm{fin}}_{\mathbb{Z},\pBorel}}
\newcommand{\perptimes}{\otimes_{\Delta^{\perp}}}
\newcommand{\mulpoles}{\mathcal{P}^{\#}}
\newcommand{\poles}{\mathcal{P}}
\newcommand{\roots}{\mathcal{R}}
\newcommand{\lw}[1]{\mathfrak{r}_{#1}}
\newcommand{\dv}{\mathbf{s}}
\newcommand{\ftdim}{\mathrm{dim_{ft}}}
\newcommand{\ftqc}{\chi_q^\mathrm{ft}}
\newcommand{\mon}{\mathbf{m}}
\newcommand{\depth}{\mathrm{depth}}
\newcommand{\ord}{\mathrm{ord}}
\newcommand{\mlw}{\mathscr{X}}

\title{Cluster structures on finite-type modules for quantum toroidal \(\fr{gl}_1\)}
\author{Lior Silberberg}
\date{}

\begin{document}

	\maketitle
	
	\begin{abstract}
		We study the representation theory of the Borel subalgebra \(\pBorel\) of quantum toroidal \(\fr{gl}_1\), with particular interest in the category of finite-type modules. Notably, we give a criterion for simplicity of tensor products of simple finite-type modules which effectively allows us to work within a skeleton monoidal subcategory. \par
		Inside the skeleton, we define a monoidal subcategory \(\mathcal{C}_1\) and prove that it is a (strong) monoidal categorification of a cluster algebra of type \(A_\infty\), both in the ungraded and graded cases. This is a first step toward proving a conjecture of Feigin--Jimbo--Miwa--Mukhin concerning a cluster structure on the Grothendieck ring of finite-type \(\pBorel\)-modules.
	\end{abstract}
	
	\setcounter{tocdepth}{1} 
	{\hypersetup{linkcolor=black}\tableofcontents}
	
	\section{Introduction}

	\subsection{Overview}
	The quantum toroidal \(\fr{gl}_1\) algebra \(\qtgl\), also known as the Ding--Iohara--Miki algebra \cite{Ding-Iohara,Miki} or the elliptic Hall algebra \cite{Burban-Schiffmann}, is an associative \(\mathbb{C}\)-algebra that depends on two generic parameters \(q,t \in \mathbb{C}^\times\). Over the last two decades, \(\qtgl\) has been studied in connection with many areas of mathematics and mathematical physics, including equivariant \(K\)-theory of Hilbert schemes of points on \(\mathbb{C}^2\) \cite{FeiginTsymbaliuk2011, SchiffmannVasserot2013}, Macdonald polynomials and spherical double affine Hecke algebras \cite{SchiffmannVasserot2011}, the HOMFLYPT skein algebra of the torus \(T^2\) \cite{MortonSamuelson2017}, deformed \(\mathcal{W}\)-algebras \cite{FeiginJimboMukhinVilkoviskiy}, and 5d gauge theories \cite{AwataFeiginShiraishi}. In parallel, the affine \(\fr{gl}_1\) Yangian (a rational degeneration of \(\qtgl\)) and its shifted versions have been studied in the context of geometric representation theory, see, for example,  \cite{MaulikOkounkov,TsymbaliukYangian,COZZ}. \par
	
	The algebra \(\qtgl\) and its representation theory were investigated in a series of papers \cite{FFJMM1, FFJMM2, FJMM2}, where families of simple \(\qtgl\)-modules were constructed. Later, building on these results, and following the approach of \cite{HJ} and \cite{FH} for quantum affine algebras, Feigin, Jimbo, Miwa, and Mukhin introduced the Borel subalgebra \(\pBorel\) of \(\qtgl\) in \cite{FJMM} and developed its representation theory to derive Baxter's \(TQ\)-relations and the Bethe ansatz equations for the associated quantum integrable systems. \par	
	
	One of the main results of \cite{FJMM} is the construction of two special families of simple \(\pBorel\)-modules, which fit into short exact sequences resembling cluster-theoretic exchange relations. In \cite[Conjecture 4.22]{FJMM}, the authors then conjecture that the Grothendieck ring of a suitable category of \(\pBorel\)-modules admits a cluster structure in which these short exact sequences correspond to first-step mutations. \par
	
	The theory of monoidal categorification of cluster algebras was initiated in the seminal paper \cite{HL-2010}, where Hernandez and Leclerc showed that certain monoidal categories arising from the representation theory of quantum affine algebras categorify cluster algebras. More explicitly, we say that a monoidal category \(\mathcal{C}\) is a monoidal categorification of a cluster algebra \(\mathcal{A}\) if the Grothendieck ring of \(\mathcal{C}\) is isomorphic to \(\mathcal{A}\), and cluster monomials are classes of simple objects in \(\mathcal{C}\) under this isomorphism. \par
	
	Since then, the theory has been extensively developed, particularly in the context of quantum affine algebras \cite{Nak11,HL-KRmodules,HL-borel,BritoChari,Qin,KKOP} and their shifted counterparts \cite{GHL1,GHL2,Kamnitzeretal}, as well as for quiver Hecke algebras \cite{KKKO} and affine Grassmannians \cite{CW}. \par
	
	However, the representation theory of quantum affine algebras is much more developed than that of quantum toroidal algebras (and \(\qtgl\) in particular). A major obstacle is that the algebra \(\qtgl\) and its Borel subalgebra \(\pBorel\) do not admit simple finite-dimensional modules of dimension greater than one. As a consequence, we do not obtain duality functors on natural categories of interest. Even with the recent results of \cite[Section 6.6]{NegutO}, computation of \(q\)-characters and behavior under the tensor product remain extremely complicated. Furthermore, the theory of \(R\)-matrices is not yet developed enough to mimic the ideas of \cite{KKKO,KKOP}. So establishing a monoidal categorification in the setting of quantum toroidal algebras is substantially more challenging. \par
	In this paper, we overcome these difficulties for a monoidal category \(\mathcal{C}_1\) of finite-type \(\pBorel\)-modules, obtaining the first monoidal categorifications for quantum toroidal algebras. 
	
	\subsection{Content of the paper}
	Throughout the paper, we work inside the monoidal category \(\OBorel\), which is an \(\mathcal{O}\)-type category for \(\pBorel\). We mostly work with finite-type modules in \(\OBorel\), which are modules with finitely many different \(\ell\)-weights with respect to the action of the loop Cartan subalgebra. Note, however, that such modules are not finite-dimensional in general. \par
	We begin by further developing the representation theory of finite-type \(\pBorel\)-modules and their theory of \(q\)-characters. We then define the category \(\Ofin\) of finite-length finite-type \(\pBorel\)-modules and show it is closed under tensor product. We further introduce  the ring homomorphism \(\ftqc: K_0(\Ofin)\rightarrow \mathbb{Z}[\mlw][\dv,\dv^{-1}]\), which is a finite version of the \(q\)-character morphism on \(\Ofin\). Here \(\mlw\) is a commutative group of monomials generated by formal variables \(X_u\) and \(x_u\) with \(u \in \mathbb{C}^\times\), which encode the \(\ell\)-weights of modules. \par
	There is a bijection between the monomials \(m \in \mlw\) and the simple modules \(L(m)\) in \(\OBorel\) (up to a degree shift). One major technical difficulty in working with the category \(\Ofin\) is that there does not exist a general classification of its simple modules. So if \(m\) is a monomial in \(\mlw\), there is no general way of knowing whether the simple module \(L(m) \in \OBorel\) is of finite type. Hence a key step in studying the category \(\Ofin\) is to classify its simple modules. This, however, seems like a hard problem to address directly. In order to do so, we begin by studying the behavior of simple modules in \(\OBorel\) under tensor products. \par
	In particular, we show that the denominator of \(m\) encodes important information about \(L(m)\). Namely, if \(X_u\) appears in the denominator of \(m\), the module \(L(m)\perptimes L(X_u)\) admits two explicit simple modules as composition factors. This observation turns out to be a crucial ingredient in proving the main results of this paper. \par
	First, it allows us to prove the following fundamental structural property of the category \(\Ofin\). 
	\begin{theorem}\label{intro skeleton}
		Let \(L(m_1)\) and \(L(m_2)\) be simple modules in \(\Ofin\) such that if \(X_u\) appears in \(m_1\) and \(X_v\) appears in \(m_2\), then \(u \notin vq^\mathbb{Z}t^\mathbb{Z}\). Then \(L(m_1)\perptimes L(m_2) \simeq L(m_1m_2)\), and in particular it is simple.
	\end{theorem}
	See \Cref{simple tensor blocks} and \Cref{corollary disjoint tensor} for precise statements. This is an analog of the simplicity criterion for the tensor product of simple modules over quantum affine algebras given in \cite{Chari-braid}. \Cref{intro skeleton} allows us to define a skeleton subcategory \(\OZfin\) which contains all the essential information on the behavior of simple modules in \(\Ofin\) under the tensor product. \par
	Subsequently, we introduce the notion of balanced monomials, which is a simple combinatorial condition on monomials. We show that if \(L(m)\) is a simple module of finite type, then \(m\) is balanced. Using this notion, we can define a subcategory \(\mathcal{C}_1\) of \(\OZfin\) and show it is closed under the tensor product. \par
	The category \(\mathcal{C}_1\) fits in the framework of monoidal categorification proposed by \cite{FJMM} (which we reformulate here, see also \Cref{conjecture fix}).
	\begin{conjecture}[{\cite[Conjecture 4.22]{FJMM}}]\label{intro conjecture}
		The category \(\OZfin\) is a monoidal categorification of a cluster algebra. 
	\end{conjecture}
	Finally, we study the connection between the category \(\mathcal{C}_1\) and an appropriate cluster algebra \(\mathcal{A}\) coming from a quiver (see \Cref{figure gamma1}), which captures the exchange relation discovered in \cite{FJMM} that we mentioned earlier. The cluster algebra \(\mathcal{A}\) admits a geometric model in the form of triangulations of an infinite strip. Using the tools developed in the paper together with this geometric model, we prove the following theorem.
	\begin{theorem}\label{intro cat}
		The category \(\mathcal{C}_1\) is a strong monoidal categorification of a cluster algebra \(\mathcal{A}\) of type \(A_\infty\) (linearly oriented, infinite in both directions) with frozen variables. Explicitly, there is a ring isomorphism \(K_0(\mathcal{C}_1) \simeq \mathcal{A}\) under which:
		\begin{enumerate}
			\item cluster monomials are classes of simple modules,
			\item the class of every simple module in \(\mathcal{C}_1\) is a cluster monomial. 
		\end{enumerate}
	\end{theorem}
	In particular, every simple module in the category \(\mathcal{C}_1\) is real. The category \(\mathcal{C}_1\) is an analog of the categories of the same name of Hernandez--Leclerc \cite{HL-2010}. One feature of the categories \(\Ofin\) and \(\OZfin\) is that they come equipped with a \(\mathbb{Z}\)-grading. We also establish a graded version of this monoidal categorification.
	\begin{theorem}\label{intro graded cat}
		The graded Grothendieck ring \(K_0^\mathbb{Z}(\mathcal{C}_1)\) is isomorphic to a cluster algebra \(\mathcal{A}^\vee\), where the grading is captured by an additional frozen variable. Under this isomorphism:
		\begin{enumerate}
			\item cluster monomials are classes of simple modules,
			\item the class of every simple module in \(\mathcal{C}_1\) is a cluster monomial. 
		\end{enumerate}
	\end{theorem}
	Thus \Cref{intro cat} and \Cref{intro graded cat} establish a first non-trivial subcase of \Cref{intro conjecture}. Furthermore, they are the first examples of monoidal categorification in the setting of double-parameter quantum toroidal algebras. \par
	Let us remark that the results for \(\mathcal{C}_1\) in fact hold for a more generally defined family of categories \(\mathcal{C}_1(u,i)\) that depend on a spectral parameter \(u \in \mathbb{C}^\times\) and an integer \(i \in \{1,2,3\}\). In this notation, \(\mathcal{C}_1 = \mathcal{C}_1(1,3)\). For more details, see \Cref{general C1} and \Cref{general C1 graded}. \par
	
	In work in progress, we study the connection between the above results and the representation theory of shifted quantum toroidal \(\fr{gl}_1\) \cite{Bourgine} and more generally of the shifted quiver quantum toroidal algebras of \cite{NoshitaWatanabe}.
	
	\subsection{Structure of the paper}
	
	\Cref{section background} gives the necessary results on the algebra \(\qtgl\) and its Borel subalgebra \(\pBorel\), following closely the work of Feigin--Jimbo--Miwa--Mukhin. In particular, we recall the construction of the algebras \(\qtgl\) and \(\pBorel\) and introduce the categories \(\mathcal{O}_\qtgl\) and \(\OBorel\), the associated theory of \(q\)-characters, and fundamental results on the representation theory of \(\pBorel\). \par
	In \Cref{section q-char} we develop the theory of finite-type \(q\)-characters and finite-type dimensions which are suitable for the study of finite-type \(\pBorel\)-modules. We introduce the category \(\Ofin\) of finite-length finite-type \(\pBorel\)-modules, and show it is closed under tensor product. We finish the section by performing concrete computations of \(q\)-characters which are essential to establish the monoidal categorifications of \Cref{intro cat} and \Cref{intro graded cat}. \par
	\Cref{section bounds} is devoted to studying the behavior of certain tensor products of simple modules in \(\OBorel\) and \(\Ofin\). \par
	In \Cref{section skeleton} we study the simplicity of tensor products of simple modules in \(\Ofin\). In particular, we establish \Cref{intro skeleton} and introduce the skeleton subcategory \(\OZfin\). We introduce the notion of balanced monomials and study their connection to simple modules in \(\Ofin\). \par
	In \Cref{section categorification} we prove \Cref{intro cat}, using the results obtained in the preceding sections. \par
	Finally, \Cref{section graded} promotes the results of \Cref{section categorification} to the graded case, thus establishing \Cref{intro graded cat}.
	
	\subsection*{Use of AI}
	All mathematical results and the text of this paper were produced without the use of AI, and are the author's original work. AI tools were used only at a late stage to proofread the manuscript and check for typos and minor slips. 
	
	\subsection*{Acknowledgments}
	I would like to thank my advisors David Hernandez and Yann Palu for their guidance and support. I also thank Ricardo Canesin for useful comments on a draft of this manuscript. This project has received funding from the European Union’s Horizon Europe research and innovation programme under the Marie Skłodowska-Curie grant agreement n° 101126554. \par 
	Co-Funded by the European Union. Views and opinions expressed are however those of the author only and do not necessarily reflect those of the European Union. Neither the European Union nor the granting authority can be held responsible for them. \def\svgwidth{3.6em}
\begingroup%
  \makeatletter%
  \providecommand\color[2][]{%
    \errmessage{(Inkscape) Color is used for the text in Inkscape, but the package 'color.sty' is not loaded}%
    \renewcommand\color[2][]{}%
  }%
  \providecommand\transparent[1]{%
    \errmessage{(Inkscape) Transparency is used (non-zero) for the text in Inkscape, but the package 'transparent.sty' is not loaded}%
    \renewcommand\transparent[1]{}%
  }%
  \providecommand\rotatebox[2]{#2}%
  \newcommand*\fsize{\dimexpr\f@size pt\relax}%
  \newcommand*\lineheight[1]{\fontsize{\fsize}{#1\fsize}\selectfont}%
  \ifx\svgwidth\undefined%
    \setlength{\unitlength}{2167.83728027bp}%
    \ifx\svgscale\undefined%
      \relax%
    \else%
      \setlength{\unitlength}{\unitlength * \real{\svgscale}}%
    \fi%
  \else%
    \setlength{\unitlength}{\svgwidth}%
  \fi%
  \global\let\svgwidth\undefined%
  \global\let\svgscale\undefined%
  \makeatother%
  \begin{picture}(1,0.18682214)%
    \lineheight{1}%
    \setlength\tabcolsep{0pt}%
    \put(0,0){\includegraphics[width=\unitlength,page=1]{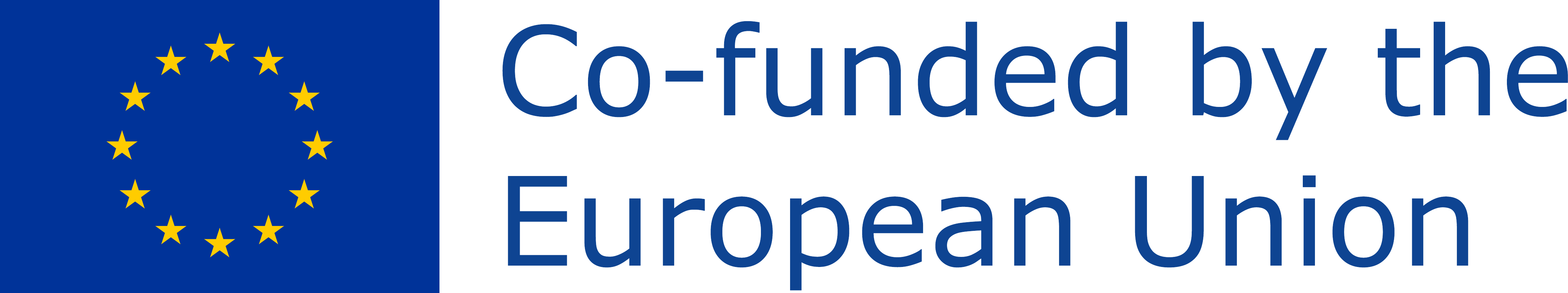}}%
  \end{picture}%
\endgroup%

	\section{Background on quantum toroidal \(\fr{gl}_1\) and its Borel subalgebra}\label{section background}
	In this section, we recall necessary definitions and useful results regarding the quantum toroidal algebra \(\qtgl\) and its Borel subalgebra \(\pBorel\). These results are not new, but some of them are presented in a way adapted to the development of the paper, thus their formulation may differ slightly from other references. We follow \cite{FJMM} closely, see also \cite[Chapter 2]{Tsymbaliuk-shuffle}. \par
	
	\subsection{The algebra \(\qtgl\) and its Borel subalgebra \(\pBorel\)} Let \(q_1 ,q_2, q_3 \in \mathbb{C}^\times\) be complex numbers which satisfy \(q_1q_2q_3 = 1\). We assume that for \(a,b,c \in \mathbb{Z}\), the equality \(q_1^a q_2^b q_3^c = 1\) holds if and only if \(a = b = c\). Let \(\tilde{q}\) be a choice of a square root for \(q_2\). We will also write \(q\) for \(q_3\) and \(t\) for \(q_1\), as it will often be more convenient. These quantum parameters will be fixed throughout the paper. \par
	Let us recall the formal delta function \(\delta(z) = \sum_{n \in \mathbb{Z}} z^n \in \mathbb{C}[[z,z^{-1}]]\). It has the property that \(\delta(z)f(z) = \delta(z)f(1)\) for any \(f(z) \in \mathbb{C}[z,z^{-1}]\). \par
	We define \(g(z,w) = (z-q_1w)(z-q_2w)(z-q_3w)\) and \(\kappa_r = (1-q_1^r)(1-q_2^r)(1-q_3^r)\) for \(r \in \mathbb{Z}\). 
	
	\begin{definition}\label{qtgl}
		The algebra \(\qtgl\) is the unital and associative \(\mathbb{C}\)-algebra generated by \(e_n\) and \(f_n\) for \(n \in \mathbb{Z}\), \(h_r\) for \(r \in \mathbb{Z}\setminus \{0\}\), the invertible elements \(D\), \(D^\perp\), and the central invertible elements \(C\) and \(C^\perp\), subject to the following relations:
		\begin{gather*}
			De_nD^{-1} =  \tilde{q}^{-n}e_n \qquad Df_nD^{-1} = \tilde{q}^{-n}f_n \qquad Dh_rD^{-1} =  \tilde{q}^{-r}h_r \\ 
			D^\perp e_n {(D^\perp)}^{-1} = \tilde{q}e_n \qquad D^\perp f_n{(D^\perp)}^{-1} = \tilde{q}^{-1}f_n  \qquad [D^\perp,h_r]=[D^\perp,D] = 0 \\
			[h_r,h_s] = \delta_{r,-s} \frac{1}{r} \frac{C^r-C^{-r}}{\kappa_r} \qquad [h_r,e_n] = - \frac{1}{r}e_{n+r}C^{\min(0,-r)} \qquad [h_r,f_n] = \frac{1}{r}f_{n+r}C^{\max(0,-r)} \\
			g(z,w)e(z)e(w)+g(w,z)e(w)e(z) = 0 \qquad [e_n,[e_{n-1},e_{n+1}]] = 0 \\ g(w,z)f(z)f(w)+g(z,w)f(w)f(z) = 0 \qquad [f_{n},[f_{n-1},f_{n+1}]] = 0 \\
			\kappa_1 [e(z),f(w)] = \delta\left(C\frac{w}{z}\right)\psi^+(w) - \delta\left(C\frac{z}{w}\right)\psi^-(z) 
		\end{gather*}
		for all \(n \in \mathbb{Z}\), \(r,s \in \mathbb{Z}\setminus \{0\}\). We have used the expressions
		\begin{gather*}
			e(z) = \sum_{n \in \mathbb{Z}} e_nz^{-n} \qquad f(z) = \sum_{n \in \mathbb{Z}} f_nz^{-n} \qquad  \psi^\pm(z) = (C^\perp)^{\mp1} \exp\left(\sum_{r=1}^\infty \kappa_r h_{\pm r} z^{\mp r} \right).
		\end{gather*}
	\end{definition}
	
	The algebra \(\qtgl\) is \(\mathbb{Z}^2\)-graded. Its subspace of homogeneous elements of degree \((\nu_1,\nu_2)\) is 
	\begin{align*}
		\qtgl_{(\nu_1,\nu_2)} = \{x \in \qtgl \mid D^\perp x {(D^\perp)}^{-1} = \tilde{q}^{\nu_1}x,\  DxD^{-1} = \tilde{q}^{-\nu_2}x\}.
	\end{align*}
	We call the first coordinate \(\nu_1\) the principal degree, and the second coordinate \(\nu_2\) the horizontal degree. For example, the generator \(e_n\) has principal degree \(1\) and horizontal degree \(n\). Similarly, the generator \(f_n\) has principal degree \(-1\) and horizontal degree \(n\). Since we mostly care about the principal degree, we also introduce the notation
	\begin{align*}
		\qtgl_{\nu} = \bigoplus_{\nu_2 \in \mathbb{Z}} \qtgl_{(\nu,\nu_2)}
	\end{align*}
	for \(\nu \in \mathbb{Z}\). \par
	We denote by \(\dv\) the automorphism of \(\qtgl\) given by \(\dv(D^\perp) = \tilde{q}D^\perp\), and by the identity on the remaining generators that appear in \Cref{qtgl}. \par
	The algebra \(\qtgl\) has an order four automorphism \(\theta\) which is determined by
	\begin{gather*}
		\theta(e_0) = h_{-1} \quad \theta(h_{-1}) = f_{0} \quad \theta(f_0) = h_{1} \quad \theta(h_1) = e_0 \\
		\theta(C^\perp) = C \quad \theta(C^{-1}) = {C^\perp} \quad \theta(D^\perp) = D \quad \theta(D^{-1}) = {D^\perp}
	\end{gather*}
	see \cite[Proposition 3.2]{Miki}. It restricts to a linear isomorphism \(\theta: \qtgl_{(\nu_1,\nu_2)} \rightarrow \qtgl_{(\nu_2,-\nu_1)}\) for all \((\nu_1,\nu_2) \in\mathbb{Z}^2\). For an element \(x \in \qtgl\) we write \(x^\perp \coloneq \theta^{-1}(x)\).
	
	\begin{definition}
		The subalgebra \(\pBorel\) of \(\qtgl\) is the subalgebra generated by \(e_n^\perp\) for \(n \in \mathbb{Z}\), \(h_r^\perp\) for \(r \in \mathbb{Z}_{>0}\), \(C\), \(C^\perp\), \(D\) and \(D^\perp\). 
	\end{definition}
	
	\begin{theorem}
		The algebra \(\pBorel\) admits three (unital) subalgebras \(\pBorel_+\), \(\pBorel_0\), \(\pBorel_-\) such that 
		\begin{align*}
			\pBorel_+ \subseteq \bigoplus_{\nu \in \mathbb{Z}_{>0}} \qtgl_{\nu}, \quad \pBorel_0 \subseteq \qtgl_{0}, \quad \pBorel_- \subseteq \bigoplus_{\nu \in \mathbb{Z}_{<0}} \qtgl_{\nu},
		\end{align*}
		and we have the following triangular decomposition  \(\pBorel \simeq \pBorel_- \otimes \pBorel_0 \otimes \pBorel_+ \).
	\end{theorem}
	
	\begin{proof}
		This follows from \cite[Theorem 4.5]{Burban-Schiffmann}, using a different realization of the algebra \(\qtgl\). See also the discussion in \cite[Section 2.2]{FJMM}.
	\end{proof}
	
	The algebra \(\qtgl\) admits a topological Hopf algebra structure \((\qtgl,\Delta,\varepsilon, S)\). This structure can be transported to \(\qtgl\) via the automorphism \(\theta^{-1}\) to give a different topological Hopf algebra structure which is denoted by \((\qtgl,\Delta^\perp,\varepsilon^\perp, S^\perp)\). The transported structure equips \(\pBorel\) with a topological Hopf algebra structure, such that \((\pBorel,\Delta^\perp,\varepsilon^\perp, S^\perp)\) becomes a Hopf subalgebra of \(\qtgl\). As the formulas for their coproducts, counits and antipodes will not play an important role in this paper, we will not give them here. We refer the interested reader to \cite[Section 2.3]{FJMM}.
	
	\subsection{The categories \(\mathcal{O}_\qtgl\) and \(\OBorel\)}\label{subsection category O} We would like to consider certain categories of representations, which are analogs of category \(\mathcal{O}\) in our context. \par
	From here on we do not wish to consider the generator \(D\) as part of our algebra, so by abuse of notation we will write \(\qtgl\) for its subalgebra which is generated by all the generators in \Cref{qtgl}, except for \(D\). We do the same for \(\pBorel\). \par
	For an \(\qtgl\)-module (respectively \(\pBorel\)-module) \(V\), a complex number \(a \in \mathbb{C}^\times\) and \(n \in \mathbb{Z}\), we define
	\begin{align*}		
		\qquad V_{(a,n)} \coloneq \{v\in V \mid D^\perp v = \tilde{q}^n v,\  \psi_0^+ v = av\},
	\end{align*}
	where \(\psi_0^+\) is the first term of the series \(\psi^+(z) = \sum_{n\geq 0}\psi^+_n z^{-n}\).
	\begin{definition}
		The category \(\mathcal{O}_\qtgl\) (respectively \(\OBorel\)) is the category consisting of \(\qtgl\)-modules (respectively \(\pBorel\)-modules) \(V\) which satisfy the following conditions.
		\begin{enumerate}
			\item The generator \(C\) acts by \(1\). 
			\item There exists a finite set \(A \subseteq \mathbb{C}^\times\) such that  \(V = \bigoplus_{(a,n) \in A\times \mathbb{Z}}V_{(a,n)}\) as vector spaces. \par
			\item The dimension \(\dim V_{(a,n)}\) is finite for all \((a,n) \in A\times\mathbb{Z}\). 
			\item For any \(a \in A\), we have \(V_{(a,n)} = 0\) for \(n\) large enough. 
		\end{enumerate}
	\end{definition}
	According to \cite[Lemma 3.3]{FJMM}, the restriction functor \(\mathcal{O}_\qtgl \rightarrow \OBorel\) sends simple modules to simple modules. \par	
	The coproduct \(\Delta^\perp\) gives rise to a well defined tensor product \(\perptimes\) for modules in the categories \(\mathcal{O}_\qtgl\) and \(\OBorel\).
	\begin{remark}
		The coproduct \(\Delta\) is usually ill-defined on \(V\otimes_{\mathbb{C}} W\) for modules \(V, W \in \mathcal{O}_\qtgl\). This is also the case for modules in \(\OBorel\).
	\end{remark}
	The modules in \(\OBorel\) actually admit a finer decomposition, into \(\ell\)-weight spaces. Let \(\lw{\pBorel}\) be the set of all complex rational functions in one variable that are regular and non-zero at \(\infty\). For \(\Psi \in \lw{\pBorel}\) let \(\Psi^+(z) \in \mathbb{C}[[z^{-1}]]\) denote its expansion at \(\infty\). For a module \(V\) in \(\OBorel\), a rational function \(\Psi \in \lw{\pBorel}\) and \(n \in \mathbb{Z}\), we write
	\begin{align*}
		V_{(\Psi,n)} = \{v \in V \mid D^\perp v = \tilde{q}^n v, \ (\psi^+(z) - \Psi^+(z))^N v = 0 \text{ for \(N\) large enough}\}.
	\end{align*}
	Since \(V_{(\Psi,n)} \subseteq V_{(a,n)}\) for \(a = \Psi(\infty)\), the generalized eigenspace \(V_{(\Psi,n)}\) is finite dimensional for any \(\Psi \in \lw{\pBorel}\) and \(n \in \mathbb{Z}\). From the discussion in \cite[Section 3.5]{FJMM} together with \cite[Corollary 3.7 and Proposition 4.7]{FJMM} follows:
	\begin{proposition}\label{ell-weight decomposition}
		Any module \(V\) in \(\OBorel\) admits the following decomposition
		\begin{align*}
			V = \bigoplus_{(\Psi,n) \in \lw{\pBorel}\times \mathbb{Z}} V_{(\Psi,n)}
		\end{align*}
		as a vector space. \qed
	\end{proposition}
	We call the rational functions \(\Psi\) for which \(V_{(\Psi,n)} \neq 0\) the \(\ell\)-weights of \(V\). \par
	Given a module \(V \in \OBorel\), we can twist it by the automorphism \(\dv\). We denote the twisted module by \(\dv V\). It is easy to see that \((\dv V)_{(\Psi,n)} = V_{(\Psi,n-1)}\). Twisting induces an auto-equivalence \(\dv:\OBorel\rightarrow \OBorel\), which we interpret as degree shift. \par
	The following theorem is essentially due to \cite{Miki}.
	\begin{theorem}
		The simple modules in \(\OBorel\) are in bijection with \(\lw{\pBorel}\times \mathbb{Z}\). The simple module \(V\) which corresponds to \((\Psi,n)\) is the unique simple module which contains a (highest \(\ell\)-weight) vector \(v \in V\) such that \(\pBorel_+ v = 0\), \(\psi^+(z) v = \Psi^+(z)v\) and \(D^\perp v = \tilde{q}^n v\). \qed
	\end{theorem}
	We denote the simple module which corresponds to \((\Psi,0)\) by \(L(\Psi)\). Therefore \(\dv^{n}L(\Psi)\) is the simple module which corresponds to \((\Psi,n)\). A simple \(\pBorel\)-module \(L(\Psi)\) is a restriction of an \(\qtgl\)-module if and only if \(\Psi\) is also regular at \(0\) and \(\Psi(0)\Psi(\infty) = 1\), see \cite[Section 3.1]{FJMM} and \cite[Lemma 3.3]{FJMM}.
	
	\subsection{\(q\)-characters}
	Let \(\mlw\) be the commutative multiplicative group generated by the variables \(X_a\) and \(x_a\) for \(a \in \mathbb{C}^\times\), subject to the relations \(x_1 = 1\) and \(x_{a}x_b = x_{ab}\) for all \(a,b\in\mathbb{C}^\times\). We let \(d:\mlw\rightarrow \mathbb{Z}\) be the group homomorphism defined by \(d(x_u) = 0\) and \(d(X_u) = 1\) for all \(u \in \mathbb{C}^\times\). We call \(d(m)\) the degree of \(m \in \mlw\). 
	\begin{lemma}
		There is a unique group isomorphism \(\mon : \lw{\pBorel} \rightarrow \mlw\) which is determined by
		\begin{align*}
			\mon\left(a\left(1-u/z\right)\right) = x_a X_u
		\end{align*}
		for all \(a,u \in \mathbb{C}^\times\). \qed
	\end{lemma}
	Throughout the article we will identify the monomials in \(\mlw\) with the rational functions in \(\lw{\pBorel}\) via the isomorphism \(\mon\). For example, we will also write \(L(\mathbf{m}(\Psi))\) for the module \(L(\Psi)\).
	
	To a module \(V\) in \(\OBorel\) we associate the generating series with respect to \(\ell\)-weight decomposition (as in \Cref{ell-weight decomposition}):
	\begin{align*}
		\qc(V) = \sum_{(\Psi,n)\in\lw{\pBorel}\times \mathbb{Z}} \dim V_{(\Psi,n)} \cdot \mon(\Psi)\cdot \dv^{n} \in \mathbb{Z}[\mlw]((\dv^{-1})),
	\end{align*}
	where, by abuse of notation, we have again used the symbol \(\dv\), this time as a formal variable that accounts for the degree. This is actually very convenient, as demonstrated by the equality \(\qc(\dv V) = \dv\cdot\qc(V)\). We call \(\qc(V)\) the \(q\)-character of \(V\). As shown in \cite[Proposition 3.5]{FJMM}, the \(q\)-character gives rise to an injective ring homomorphism \(\qc : K_0(\OBorel) \rightarrow \mathbb{Z}[\mlw]((\dv^{-1}))\). This shows that the Grothendieck ring \(K_0(\OBorel)\) is commutative. 
	\begin{definition}\label{partial order}
		Let \(V_1\) and \(V_2\) be two modules in \(\OBorel\), and consider their classes \([V_1]\) and \([V_2]\) in the Grothendieck group. We write \([V_1] \ll [V_2]\) if there exists a \(\pBorel\)-module \(W \in \OBorel\) such that \([W] = [V_2] - [V_1]\). Similarly, we will write \(\qc(V_1) \ll \qc(V_2)\) if there exists \(W \in \OBorel\) such that \(\qc(W) = \qc(V_2)-\qc(V_1)\). It is clear that \(\qc(V_1) \ll \qc(V_2)\) if and only if \([V_1] \ll [V_2]\). 
	\end{definition}

	\begin{definition}
		For \(\Psi \in \lw{\pBorel}\) we let \(\poles(\Psi) \subseteq \mathbb{C}^\times \) be the set of its poles and \(\roots(\Psi) \subseteq \mathbb{C}^\times\) be the set of its roots. We will also write \(\poles(\mon(\Psi))\) for \(\poles(\Psi)\), and \(\roots(\mon(\Psi))\) for \(\roots(\Psi)\).
	\end{definition}
	
	It is convenient to denote by \(\mlw^+\) the submonoid of \(\mlw\) generated by \(x_a\) and \(X_a\) for \(a \in \mathbb{C}^\times\). Let \(\mlw_1\) be the subgroup of \(\mlw\) generated by \(X_a\) for \(a \in \mathbb{C}^\times\). We also define
	\begin{align*}
		\mlw_\qtgl = \{\mon(\Psi) \mid \Psi \in \lw{\pBorel} \text{ is regular at \(0\) and \(\Psi(0)\Psi(\infty) = 1\)}\}.
	\end{align*}
	For \(u \in \mathbb{C}^\times\), consider the rational function 
	\begin{align*}
		A(u) \coloneq - \frac{g(u,z)}{g(z,u)} = \frac{(1-q_1^{-1}u/z)(1-q_2^{-1}u/z)(1-q_3^{-1}u/z)}{(1-q_1u/z)(1-q_2u/z)(1-q_3u/z)}
	\end{align*}
	and its associated monomial
	\begin{align*}
		A_u \coloneq \mon(A(u)) = \frac{X_{q_1^{-1}u}X_{q_2^{-1}u}X_{q_3^{-1}u}}{X_{q_1u}X_{q_2u}X_{q_3u}} = \frac{X_{q^{-1}u}X_{t^{-1}u}X_{qtu}}{X_{qu}X_{tu}X_{q^{-1}t^{-1}u}}.
	\end{align*}
	The last equality comes from our notation \(q=q_3\) and \(t=q_1\). The monomials \(A_u\) are going to play an important role in the representation theory of modules in \(\OBorel\). We remark that they are algebraically independent. \par
	We let \(\leq\) be the smallest partial order on \(\mlw\) such that for \(m_1, m_2 \in \mlw\), we have \(m_1 \geq m_2\) if \(m_2 = m_1\cdot A_u^{-1}\) for some \(u \in \mathbb{C}^\times\).
	\begin{lemma}\label{q-character form}
		Let \(m \in \mlw\) be a monomial. The \(q\)-character of \(L(m)\) has the form 
		\begin{align*}
		\qc(L(m)) = m \cdot (1+\Sigma) \cdot \chi_0^{\max (d(m),0)},
		\end{align*}
		where \(\Sigma\) is a formal series in \(\mathbb{Z}[[\dv^{-1}A_{q^at^bu}^{-1} \mid a,b\in \mathbb{Z}, u \in \poles(m)]]\) with no constant term and non-negative coefficients, and \(\displaystyle \chi_0 = \prod_{j=1}^\infty \frac{1}{(1-\dv^{-j})^j} \in \mathbb{Z}[[\dv^{-1}]]\). In particular, \(m\) is the maximal monomial in \(\qc(L(m))\) with respect to the partial order \(\leq\) on \(\mlw\). 
	\end{lemma}
	\begin{proof}
		This follows from \cite[Corollary 3.7 and Lemma 4.16]{FJMM}.
	\end{proof}
	The expression \(\chi_0\) is the MacMahon function, which is the generating function for plane partitions.
	
	\subsection{Finite-type modules}\label{section ft modules}
	
	In general, modules in \(\OBorel\) are infinite dimensional. Nonetheless, we say a module \(V \in \OBorel\) is of finite-type if there is a finite subset \(\tilde{A} \subseteq \lw{\pBorel}\) such that
	\begin{align*}
		V = \bigoplus_{(\Psi,n)\in \tilde{A}\times \mathbb{Z}} V_{(\Psi,n)}.
	\end{align*}
	We say a finite-type module is \(k\)-finite if there are exactly \(k\) different \(\ell\)-weights appearing in the above decomposition. It is not clear, a priori, that such modules exist. In \cite[Corollary 4.8]{FJMM}, however, the authors show that \(M^+(u) \coloneq L(X_u)\) is \(1\)-finite, and they compute \(\qc(M^+(u)) = X_u \cdot \chi_0\). Moreover, they show that \(\qc(L(m)) = m\cdot \chi_0^{\max(d(m),0)}\) if and only if \(m \in \mlw^+\). More generally, for \(i,j,k \in \mathbb{Z}_{\geq 1}\) and \(u \in \mathbb{C}^\times\), they define 
	\begin{align*}
		\Psi_{N^+_{i,j,k}(u)} = \frac{(1-q^{-i}u/z)(1-t^{-j}u/z)(1-q^{k}t^{k}u/z)}{(1-u/z)}
	\end{align*}
	and show in \cite[Lemma 4.18]{FJMM} that \(N^+_{i,j,k}(u) \coloneq L\left(\Psi_{N^+_{i,j,k}(u)}\right)\) is of finite type. Further, in \cite[Theorem 4.13]{FJMM}, they show that \(N^+_{1,1,1}(u)\) is \(2\)-finite and compute
	\begin{align*}
		\qc\left(N^+_{1,1,1}(u)\right) & = \left(\frac{X_{q^{-1}u}X_{t^{-1}u}X_{qtu}}{X_{u}}+\dv^{-1}\frac{X_{qu}X_{tu}X_{q^{-1}t^{-1}u}}{X_{u}}\right)\cdot \chi_0^2 \\ & = \frac{X_{q^{-1}u}X_{t^{-1}u}X_{qtu}}{X_{u}}\left(1+\dv^{-1}A_{u}^{-1}\right)\cdot \chi_0^2.
	\end{align*}
	
	We will end this section with a useful technical result:
	
	\begin{proposition}\label{tensor with qtgl}
		Let \(V \in \mathcal{O}_\qtgl\) be an \(\qtgl\)-module and let \(M\) be a simple \(1\)-finite \(\pBorel\)-module. Then the \(\pBorel\)-action obtained by \(\Delta\) on the tensor product \(V\otimes M\) is well defined. In this case \(V\otimes_\Delta M \simeq V \perptimes M\) as \(\pBorel\)-modules. \par
		Assume, moreover, that \(V\) is simple. Let \(v \in V\) and \(m \in M\) be the highest \(\ell\)-weight vectors. Then \(V\perptimes M\) has a simple top \(L\), and the image of \(v\otimes m\) in \(L\) under the canonical quotient homomorphism is non-zero. 
	\end{proposition}
	\begin{proof}
		The first part follows from \cite[Proposition 4.2 and Proposition 4.17]{FJMM}. The second part follows from \cite[Proposition 4.3]{FJMM}.
	\end{proof}
	
	\section{Finite-type \(q\)-characters}\label{section q-char}
	
	In this section, we develop the notion of finite-type \(q\)-character \(\ftqc\) for finite-type modules in \(\OBorel\). We define the category \(\Ofin\) as the subcategory of finite-type modules of finite length in \(\OBorel\), which we show is closed under the tensor product. We then establish that \(\ftqc\) induces an injective ring homomorphism from the Grothendieck ring of \(\Ofin\). \par 
	
	Let \(m \in \mlw\) and let \(L(m)\) be the corresponding simple module in \(\OBorel\). According to \Cref{q-character form}, its \(q\)-character is of the form
	\begin{align*}
		\qc(L(m)) = f_m\cdot \chi_0^{\max(d(m),0)}
	\end{align*}
	where \(f_m\) is a formal Laurent series with non-negative coefficients in \(\mathbb{Z}\left[\mlw\right]((\dv^{-1}))\), such that every monomial \(m'\cdot \dv^{k}\) which appears in \(f_m\) satisfies \(d(m')=d(m)\). Moreover, the monomial \(m\) is the unique maximal monomial in \(f_m\) with respect to the partial order on \(\mlw\). It is also maximal with respect to the degree in \(\dv\).
	
	\begin{definition}\label{f of qc}
		Let \(f_{(-)} : \mlw \rightarrow \mathbb{Z}\left[\mathscr{X}\right]((\dv^{-1}))\) be the (set theoretic) map sending the monomial \(m\) to the Laurent series \(f_m\). 
	\end{definition}
	
	\begin{remark}
		We should keep in mind that the simple modules in \(\OBorel\) are the simple modules \(L(m)\) for \(m \in \mlw\) and all their degree shifts with respect to the action of \(D^\perp\) (see \Cref{subsection category O}). So for a simple module \(V\) in \(\OBorel\), we have \(V \simeq \dv^{n}L(m)\) for some \(n \in \mathbb{Z}\) and \(m \in \mlw\), therefore \(\qc(V) = \dv^{n}\cdot f_m \cdot \chi_0^{\max(d(m),0)}\).
	\end{remark}
	
	\begin{proposition}\label{finite character}
		Let \(m \in \mlw\). The simple module \(L(m)\) is of finite-type if and only if \(f_{m}\) is a Laurent polynomial in \(\dv\) (that is, a finite sum not an infinite Laurent series). In particular, if \(L(m)\) is of finite-type, then either \(m = x_a\) for some \(a \in \mathbb{C}^\times\), or \(d(m) > 0\). 
	\end{proposition}
	
	\begin{proof}
		The first claim in the proposition follows immediately from \Cref{q-character form}. \par
		The second claim is a direct consequence of the first. Indeed, if \(L(m)\) is of finite-type, then \(f_{m}\) is a Laurent polynomial in \(\dv\). If \(d(m) \leq 0\), then the \(q\)-character formula \(\qc(L(m)) = f_{m} \cdot \chi_0^{\max(d(m),0)}\) implies that \(L(m)\) is a finite dimensional module. This is the case if and only if \(m = x_a\) for some \(a \in \mathbb{C}^\times\).
	\end{proof}
	
	\begin{definition}
		We let \(\Ofin\) be the full subcategory of \(\OBorel\) consisting of finite-type modules which have finite length.
	\end{definition}
	
	\begin{remark}
		The condition that modules in \(\Ofin\) have finite length does not appear in \cite{FJMM}. However, this is a reasonable assumption which is justified by the next proposition.
	\end{remark}
	
	\begin{proposition}\label{finite-length-tensor}
		Let \(V_1\) and \(V_2\) be two simple modules in \(\Ofin\). Then \(V_1\perptimes V_2\) has finite length. In particular, \(\Ofin\) is closed under \(\perptimes\).
	\end{proposition}
	
	\begin{proof}
		Without loss of generality, we assume \(V_1 = L(m_1)\) and \(V_2 = L(m_2)\) for some \(m_1, m_2 \in \mathscr{X}\). Set \(d = d(m_1)+d(m_2) \geq 0\).  Let \(I\) be an index set and for each \(i \in I\) let \(\tilde{m}_i \in \mlw\) and \(a_i \in \mathbb{Z}\) be such that
		\begin{align*}
			f_{m_1}\cdot f_{m_2} \cdot \chi_0^{d} = \chi_q(V_1)\cdot \chi_q(V_2) = \chi_q(V_1 \perptimes V_2) = \sum_{i\in I} \dv^{a_i}\cdot \chi_q(L(\tilde{m}_i)).
		\end{align*}
		From \Cref{finite character} we know that \(f_{m_1}\cdot f_{m_2}\) is a finite sum. From the structure of \(q\)-characters we know that if \(m'\cdot \dv^k\) is a monomial that appears as a summand in \(f_{m_1}\cdot f_{m_2}\), then \(d(m') = d\). This, in particular, holds for the monomials \(\tilde{m}_i\) for \(i\in I\). Therefore
		\begin{align*}
			f_{m_1}\cdot f_{m_2} \cdot \chi_0^{d} = \sum_{i\in I} \dv^{a_i}\cdot f_{\tilde{m}_i} \cdot \chi_0^{d}.
		\end{align*}
		It follows that the index set \(I\) must be finite, and the product \(V_1 \perptimes V_2\) has finite length.
	\end{proof}
	
	The following corollary is immediate.
	
	\begin{corollary}[finite-type \(q\)-character]\label{f.t character}
		The function \(f_{(-)}:\mlw \rightarrow \mathbb{Z}\left[\mlw\right]((\dv^{-1}))\) gives rise to an injective ring homomorphism \(\ftqc:K_0(\Ofin) \rightarrow \mathbb{Z}\left[\mathscr{X}\right][\dv, \dv^{- 1}]\) satisfying \(\ftqc(L(m)) = f_{m}\) for all \(m \in \mlw\) with \(L(m)\) in \(\Ofin\). \qed
	\end{corollary}
	
	\begin{remark}
		The finite-type \(q\)-character can be seen as an analog of the positive prefundamental character which was introduced in \cite[Section 5C]{HL-borel}.
	\end{remark}
	
	\begin{remark}\label{qc-ftqc}
		Consider the injective ring homomorphism \(\mathbb{Z}[\mlw][\dv,\dv^{-1}] \rightarrow \mathbb{Z}[\mlw]((\dv^{-1}))\) defined by sending a monomial \(\dv^k\cdot m\) to the formal Laurent series \(\dv^k\cdot m\cdot \chi_0^{d(m)}\). This morphism fits into the commutative diagram
		\begin{center}
		\begin{tikzcd}
			{K_0(\Ofin)} & {\mathbb{Z}[\mlw][\dv,\dv^{-1}]} \\
			{K_0(\OBorel)} & {\mathbb{Z}[\mlw]((\dv^{-1}))}
			\arrow[hook, "\ftqc", from=1-1, to=1-2]
			\arrow[hook, from=1-1, to=2-1]
			\arrow[hook, from=1-2, to=2-2]
			\arrow[hook, "\qc"', from=2-1, to=2-2]
		\end{tikzcd}.
		\end{center}
		In particular, when considering modules in \(\Ofin\), we do not lose any information by working with \(\ftqc\) instead of \(\qc\). 
	\end{remark}
	
	Let \(V_1,V_2 \in \Ofin\) be two finite-type \(\pBorel\)-modules. Following \Cref{partial order}, we will write \(\ftqc(V_1) \ll \ftqc(V_2)\) if there exists \(W \in \Ofin\) such that \(\ftqc(W)=\ftqc(V_2)-\ftqc(V_1)\). Clearly \(\ftqc(V_1) \ll \ftqc(V_2)\) if and only if \([V_1] \ll [V_2]\), which is also equivalent to \(\qc(V_1) \ll \qc(V_2)\).

	\begin{definition}[finite-type dimension]
		Let \(\mathrm{ev} : \mathbb{Z}\left[\mathscr{X}\right][\dv,\dv^{-1}] \rightarrow \mathbb{Z}\) be the ring homomorphism sending \(\dv\) and all \(m \in \mathscr{X}\) to \(1\). \par
		We define the finite-type dimension \(\ftdim: K_0(\Ofin) \rightarrow \mathbb{Z}\) as the composition \(\mathrm{ev}\circ \ftqc\). By construction, any finite-type module has a well defined finite-type dimension, and \(\ftdim(V)\) is a non-negative integer for any module \(V\) in \(\Ofin\). 
	\end{definition}
	
	The finite-type dimension is going to play an important role in the proof of the main theorem. Let us point out some obvious, yet essential, properties of \(\ftdim\). For two finite-type modules \(V_1\) and \(V_2\) we have \(\ftdim(V_1\perptimes V_2) = \ftdim(V_1)\cdot\ftdim(V_2)\). If \(W\) is a subquotient of \(V_1\), then \(\ftdim(W) \leq  \ftdim(V_1)\). \par

	In the following lemma, the symbol \(\bm{\lambda}\) denotes a plane partition, which we think of as its set of boxes \((a,b,c) \in \mathbb{Z}_{\geq 1}^3\). The notation \(\bm{\lambda} \leq (i,j,k)\) means that for any \((a,b,c) \in \bm{\lambda}\), we have \(a\leq i\), \(b \leq j\) and \(c \leq k\). Since this is the only place in the paper where we use the notation, we refer the reader to \cite{FJMM} for further explanation of the use of plane partitions in this context.
	
	\begin{lemma}\label{N-q-char}
		Let \(i,j,k \in \mathbb{Z}_{>0}\) and consider the simple module \(N^+_{i,j,k}(u)\), as in \Cref{section ft modules}. Its \(q\)-character is given by
		\begin{align}\label{q-character-formula}
			\qc(N^+_{i,j,k}(u)) = \frac{X_{q^{-i}u}X_{t^{-j}u}X_{q^{k}t^{k}u}}{X_{u}}\left[\sum_{\bm{\lambda}\leq (i,j,k)}\prod_{(a,b,c) \in \bm{\lambda}} \dv^{-1}\cdot A^{-1}_{q^{c-a}t^{c-b}u}\right]\chi_0^2.
		\end{align}
	\end{lemma}
	
	\begin{proof}
		Set \(\Psi(z) = q^{-\frac{i}{2}}(1-t^{-j}u/z)(1- q^kt^{k}u/z)\). By \Cref{tensor with qtgl}, the module \(N^+_{i,j,k}(u)\) is the simple top of
		\begin{align*}
			M \coloneq L\left(q^{i/2}\frac{(1-q^{-i}u/z)}{1-u/z}\right)\otimes_{\Delta} L(\Psi(z)).
		\end{align*}
		By \cite[Corollary 4.8]{FJMM}, the module \(L(\Psi(z))\) is \(1\)-finite, where the unique generalized eigenvalue of the current \(\psi^+(z)\) is \(\Psi^+(z)\). \par
		Let \(S_0\) be the linear subspace of \(L\left(q^{i/2}\frac{(1-q^{-i}u/z)}{1-u/z}\right)\) spanned by the basis vectors \(\ket{\bm{\lambda}}\) satisfying \((1,j+1,1) \in \bm{\lambda}\) or \((1,1,k+1) \in \bm{\lambda}\). By \cite[Lemma 4.18]{FJMM}, \(S \coloneq S_0 \otimes L(\Psi(z))\) is a submodule of \(M\). Clearly \(\qc(M/S)\) is given by the right hand side of \eqref{q-character-formula}. \par
		Let \(v\) be the highest \(\ell\)-weight vector of \(L(\Psi(z))\). We write \(e_>(z) = \sum_{n=1}^\infty e_nz^{-n}\). To complete the proof, by \cite[Proposition 4.3]{FJMM} it suffices to show that any non-highest weight vector \(\ket{\bm{\lambda}} \in L\left(q^{i/2}\frac{(1-q^{-i}u/z)}{1-u/z}\right)\) which is not contained in \(S_0\) satisfies \(\Delta(e_>(z)) (\ket{\bm{\lambda}}\otimes v) \neq 0\). Let us show this is the case. We compute
		\begin{align*}
			\Delta(e_>(z)) (\ket{\bm{\lambda}}\otimes v) = (e(z)\ket{\bm{\lambda}}\otimes \Psi(z)v)_> = (\Psi(z)e(z))_>\ket{\bm{\lambda}} \otimes v.
		\end{align*}
		Let \(\bm{\mu}\) be the plane partition obtained from \(\bm{\lambda}\) by removing a box \((a,b,c)\). By assumption \(a \leq i\), \(b \leq j\) and \(c \leq k\). Therefore there is some non-zero \(\alpha \in \mathbb{C}^\times\) such that
		\begin{align*}
			(\bra{\bm{\mu}}\otimes 1) (\Psi(z)e(z))_>\ket{\bm{\lambda}} \otimes v & = \alpha(\Psi(z) \delta(q^{c-a}t^{c-b}u/z))_>v \\ & = \alpha(\Psi(q^{c-a}t^{c-b}u) \delta(q^{c-a}t^{c-b}u/z))_>v \\ 
			&  =  \alpha(q^{-\frac{i}{2}}(1-q^{a-c}t^{b-c-j})(1-q^{k+a-c}t^{k+b-c})\delta(q^{c-a}t^{c-b}u/z))_>v \neq 0,
		\end{align*}
		which concludes the proof.
	\end{proof}	
	
	For \(r \in \mathbb{Z}_{>0}\) we will set \(N^+_{r}(u) \coloneq N^+_{r,1,1}(u)\), we will also write \(N^+_0(u) \coloneq M^+(u)\). 
	
	\begin{corollary}\label{string-formula}
		For \(r \in \mathbb{Z}_{>0}\) and \(u \in \mathbb{C}^\times\) we have:
		\begin{enumerate}
			\item \(\qc(N^+_{r}(u)) = \frac{X_{q^{-r}u}X_{t^{-1}u}X_{qtu}}{X_u}\left (\sum_{p=0}^{r}\prod_{i=0}^{p-1} \dv^{-1} A_{uq^{-i}}^{-1}\right)\chi_0^2\),
			\item \(\qc(N^+_{r}(u)) = X_{q^{-r}u}X_{qu} \left( \sum_{p=0}^{r} \dv^{-p}\frac{X_{q^{1-p}tu} X_{q^{-p}t^{-1}u}}{X_{q^{-p}u} X_{q^{-p+1}u}} \right)\chi_0^2\),
			\item \(\ftdim(N^+_{r}(u)) = r+1\). 
		\end{enumerate}
	\end{corollary}
	
	\begin{proof}
		The first formula is immediate from  \eqref{q-character-formula}. The second formula follows from the first one, by a straightforward computation. The finite-type dimension of \(N^+_{r}(u)\) is an easy consequence of either of the formulas.
	\end{proof}

	\begin{remark}\label{first step}
		The relation
		\begin{align*}
			[M^+(u)][N^+_1(u)] = [M^+(q^{-1}u)][M^+(t^{-1}u)][M^+(qtu)]+\dv^{-1}[M^+(qu)][M^+(tu)][M^+(q^{-1}t^{-1}u)]
		\end{align*}
		follows directly from \Cref{string-formula}, and already appears in \cite{FJMM}.
	\end{remark}
	
	\begin{example}
		The finite-type \(q\)-character is easily obtained from the ordinary \(q\)-character, by ``dropping'' the factor corresponding to \(\chi_0\). For example, we can compute the values of \(N^+_r(u)\) for \(0\leq r \le 2\) using the formulas in \Cref{string-formula}.
		\begin{align*}
			\ftqc(N^+_0(u)) & = \ftqc(M^+(u)) = X_u \\
			\ftqc(N^+_1(u)) & = \frac{X_{q^{-1}u}X_{t^{-1}u}X_{qtu}}{X_u} + \dv^{-1} \frac{X_{qu}X_{tu}X_{q^{-1}t^{-1}u}}{X_u}  \\
			\ftqc(N^+_2(u)) & = \frac{X_{q^{-2}u}X_{t^{-1}u}X_{qtu}}{X_u} + \dv^{-1} \frac{X_{q^{-2}u}X_{qu}X_{tu}X_{q^{-1}t^{-1}u}}{X_uX_{q^{-1}u}} + \dv^{-2} \frac{X_{qu}X_{q^{-1}tu}X_{q^{-2}t^{-1}u}}{X_{q^{-1}u}} 
		\end{align*}
	\end{example}
	
	\begin{proposition}\label{exchange-relations}
		Let \(r \in \mathbb{Z}_{>1}\). The relation
		\begin{align*}
			[M^+(u)][N^+_r(u)] = [M^+(q^{-r}u)][M^+(qtu)][M^+(t^{-1}u)] + \dv^{-1}[M^+(qu)][N^+_{r-1}(q^{-1}u)]
		\end{align*}
		holds in \(K_0(\Ofin)\).
	\end{proposition}	
	\begin{proof}
		We make the computation in terms of finite-type \(q\)-characters, using the formulas of \Cref{string-formula}.
		\begin{align*}
			& \ftqc(M^+(u)) \cdot \ftqc(N^+_{r}(u))  = X_u  X_{q^{-r}u}X_{qu} \left( \sum_{p=0}^{r}\dv^{-p}\frac{X_{q^{1-p}tu} X_{q^{-p}t^{-1}u}}{X_{q^{-p}u} X_{q^{-p+1}u}} \right) \\
			& = X_{q^{-r}u}X_{qtu}X_{t^{-1}u} +  X_u  X_{q^{-r}u}X_{qu} \left( \sum_{p=1}^{r}\dv^{-p}\frac{X_{q^{1-p}tu} X_{q^{-p}t^{-1}u}}{X_{q^{-p}u} X_{q^{-p+1}u}} \right) \\
			& = X_{q^{-r}u}X_{qtu}X_{t^{-1}u} +  X_{qu}X_{q^{-r}u}X_{u} \dv^{-1}\left( \sum_{p=0}^{r-1}\dv^{-p}\frac{X_{q^{1-p}tq^{-1}u} X_{q^{-p}t^{-1}q^{-1}u}}{X_{q^{-p}q^{-1}u} X_{q^{-p+1}q^{-1}u}} \right)
			\\
			& = \ftqc(M^+(q^{-r}u))\cdot \ftqc(M^+(qtu)) \cdot \ftqc(M^+(t^{-1}u)) + \dv^{-1}\cdot\ftqc(M^+(qu)) \cdot \ftqc(N^+_{r-1}(q^{-1}u)).
		\end{align*}
		Therefore \([M^+(u)][N^+_r(u)] = [M^+(q^{-r}u)][M^+(qtu)][M^+(t^{-1}u)] + \dv^{-1} [M^+(qu)][N^+_{r-1}(q^{-1}u)]\), proving the relation.
	\end{proof}
	
	\section{Bounds on composition factors}\label{section bounds}
	
	In this section, we study some representation theoretic aspects of \(\OBorel\), with particular interest in its subcategory \(\Ofin\). The main outcome of this section is that, from the poles of the highest \(\ell\)-weights of a simple module in \(\OBorel\) we can extract important information about its behavior with respect to tensor products, see \Cref{finite depth} and \Cref{lower bound}. As a nice corollary, we give a classification of \(2\)-finite modules in \(\OBorel\). \par	
	We remind the reader that \(\mlw\) stands for the commutative multiplicative group generated by the variables \(x_u\) and \(X_u\) for all \(u \in \mathbb{C}^\times\), and that \(\mlw^+\) denotes the submonoid of \(\mlw\) generated by \(x_u\) and \(X_u\) for all \(u \in \mathbb{C}^\times\).

	\begin{lemma}\label{-1 weights}
		Let \(m \in \mlw\) and consider the simple \(\pBorel\)-module \(L(m)\). Let \(L(m)_{-1}\) be the eigenspace for the action of \(D^\perp\) on \(L(m)\) with eigenvalue \(\tilde{q}^{-1}\). Then
		\begin{align}\label{pole decomposition}
			L(m)_{-1} = L(m)_{(m,-1)}\oplus\bigoplus_{u \in \poles(m)} L(m)_{(m A^{-1}_u,-1)},
		\end{align}
		and \(L(m)_{(m A^{-1}_u,-1)} \neq 0\) for each \(u\in\poles(m)\).
	\end{lemma}
	\begin{proof}
		We give a proof for the \(d(m) \geq 0\) case since we will be ultimately interested in this case. The proof for the case \(d(m) < 0\) is similar. \par
		So assume \(d(m) \geq 0\). We can write \(m = m_1  m_2^{-1}\) with \(m_1,m_2 \in \mlw^+\), such that \(\roots(m_1)\cap\roots(m_2) = \emptyset\). Set \(M = L(m_1)\perptimes L(m_2^{-1})\), clearly \(\qc(L(m)) \ll \qc(M)\). Then decomposition \eqref{pole decomposition} follows from \cite[Corollary 3.7]{FJMM}. \par
		Now fix a pole \(u \in \poles(m)\) and let \(m_u \in \mlw^+\) be a monomial such that \(m m_u = m_3  m_4\) with \(m_3 = \frac{X_{q^{-1}u}X_{t^{-1}u}X_{qtu}}{X_u}\) and \(m_4 \in \mlw^+\) such that \(u \notin \roots(m_4)\). \par
		Since \(L(m_3m_4) = L(mm_u)\) is a composition factor of \(L(m)\perptimes L(m_u)\), we have
		\begin{align*}
			\qc(L(m_3 m_4)) \ll \chi_q(L(m))\cdot\chi_q(L(m_u)).
		\end{align*}
		In order to conclude the proof it suffices to show that \(L(m_3 m_4)_{(m_3 m_4 A^{-1}_u,-1)} \neq 0\). But this follows from \(\chi_q(L(m_3 m_4)) \ll \chi_q(L(m_3 ))\cdot\chi_q(L(m_4))\), since \(L(m_3)\perptimes L(m_4)\) is \(2\)-finite, and \(L(m_3 m_4)\) is not \(1\)-finite (and in fact \(L(m_3 m_4) \simeq L(m_3)\perptimes L(m_4)\)). 
	\end{proof}
	
	\begin{definition}
		Let \(m \in \mlw\) be such that \(L(m)\) is in \(\Ofin\). Let \(n \in \mathbb{Z}_{\leq 0}\) be the minimal degree of \(\dv\) that appears in \(\ftqc(L(m))\). We define \(\depth(m) = - n \in \mathbb{Z}_{\geq 0}\) and call it the depth of \(m\).\par
		If \(m\) is such that \(L(m)\) is not in \(\Ofin\) we say that \(m\) has infinite depth and write \(\depth(m) = \infty\).
	\end{definition}
	
	\begin{lemma}\label{finite depth}
		Let \(m \in \mlw\) be a monomial with \(\depth(m) = n < \infty\). Then for any \(u \in \poles(m)\) we have \(\depth(mX_uA^{-1}_u) < n\). 
	\end{lemma}
	
	\begin{proof}
		Since \(\depth(m) < \infty\), we can write \(m = m_1 m_2\) for some \(m_1 \in \mlw_\qtgl\) and \(m_2 \in \mlw^+\) such that \(\poles(m_1)\cap\roots(m_2) = \emptyset\). We remark that \(L(m_1)\) is a simple \(\qtgl\)-module. Let \(v\) be the highest \(\ell\)-weight vector of \(L(m_1)\). \par
		From \Cref{-1 weights}, we know that \(L(m_1)_{(m_1A^{-1}_u,-1)} \neq 0\). So by \cite[Lemma 4.15]{FJMM} we deduce there exists \(w \in L(m_1)_{(m_1A^{-1}_u,-1)}\) such that \(e(z)w = \lambda \delta(u/z) v\) for some \(\lambda \in \mathbb{C}^\times\) (see also \cite[Proposition 3.1]{Young}). \par 
		Denote by \(v'\) and \(v''\) the highest \(\ell\)-weight vectors of \(L(m_2)\) and \(L(X_u)\), respectively. According to \cite[Proposition 4.10]{FJMM}, the tensor \(v'\otimes v''\) is the highest \(\ell\)-weight vector of the simple module \(L(m_2)\perptimes L(X_u) \simeq L(m_2\cdot X_u)\). By the argument of \cite[Lemma 4.4]{FJMM}, we see that \(w\otimes v'\) is not in the kernel \(K_1\) of the canonical projection \(\pi_1 : L(m_1)\perptimes L(m_2) \twoheadrightarrow L(m_1 m_2)\), whereas \(w\otimes v' \otimes v''\) is in the kernel \(K_2\) of the canonical projection \(\pi_2 :  L(m_1)\perptimes L(m_2X_u) \rightarrow L(m_1\cdot m_2 \cdot X_u)\). Consider the following commutative diagram with exact rows and columns
		\begin{center}
		\begin{tikzcd}
			{K_1\perptimes L(X_u) } & {K_1\perptimes L(X_u)} & \\
			{K_2} & {L(m_1)\perptimes L(m_2)\perptimes L(X_u)} & {L(m_1\cdot m_2\cdot X_u)} \\
			S & {L(m_1m_2)\perptimes L(X_u)} & {L(m_1\cdot m_2\cdot X_u)}
			\arrow[equals, from=1-1, to=1-2]
			\arrow[hook, from=1-1, to=2-1]
			\arrow[hook, from=1-2, to=2-2]
			\arrow[hook, from=2-1, to=2-2]
			\arrow["p", two heads, from=2-1, to=3-1]
			\arrow["{\pi_2}", two heads, from=2-2, to=2-3]
			\arrow["{\pi_1\otimes 1}", two heads, from=2-2, to=3-2]
			\arrow[equals, from=2-3, to=3-3]
			\arrow[hook, from=3-1, to=3-2]
			\arrow[two heads, from=3-2, to=3-3]
		\end{tikzcd}.
		\end{center}
		The discussion above shows that \(p(w\otimes v'\otimes v'')\) is a highest \(\ell\)-weight vector in \(S\) of \(\ell\)-weight \(mX_uA_u^{-1}\). Therefore \(\dv^{-1}\cdot L(mX_uA_{u}^{-1})\) is a subquotient of \(S\), and hence of \(L(m)\perptimes L(X_u)\). This implies \(\dv^{-1}\cdot\ftqc(L(mX_uA_{u}^{-1})) \ll \ftqc(L(m)\perptimes L(X_u)) = \ftqc(L(m))\cdot X_u\), which concludes the proof. 
	\end{proof}
	
	We record two corollaries that immediately follow from the proof of the previous lemma.
	
	\begin{corollary}
		Let \(m_1\in\mlw\) with \(d(m_1) \geq 0\) and \(m_2 \in \mlw^+\). Then \(\mathrm{top}(L(m_1)\perptimes L(m_2)) \simeq L(m_1m_2)\). \qed
	\end{corollary}
	
	\begin{corollary}\label{lower bound}
		Let \(m\in\mlw\) with \(d(m) \geq 0\), and let \(u \in \poles(m)\). Then \(\dv^{-1} \cdot \qc(L(mX_uA_{u}^{-1})) + \qc(L(mX_u)) \ll \qc(L(m))\cdot\qc(L(X_u))\). \qed
	\end{corollary}
	
	\begin{proposition}
		For \(m \in \mlw\), the module \(L(m)\) is \(2\)-finite if and only if \(\depth(m) = 1\).
	\end{proposition}
	\begin{proof}
		If \(L(m)\) is \(2\)-finite, then clearly \(d(m) > 0\). Now \Cref{-1 weights} forces \(\ftqc(L(m)) = m + \dv^{-1}mA_{u}^{-1}\) for some \(u \in \mathbb{C}^\times\). In particular \(\depth(m) = 1\). \par
		Suppose \(\depth(m)=1\) and write \(m = m_1m_2^{-1}\) for \(m_1,m_2 \in \mlw^+\) with \(\roots(m_1) \cap \roots(m_2) = \emptyset\). Assume moreover \(m_2 \in \mlw_1\). It is an easy exercise to verify that we can find \(b \in \roots(m_2)\) such that \(qb,tb \notin \roots(m_2)\). By \Cref{finite depth}, the monomial \(mX_{b}A_{b}^{-1}\) has depth \(0\), so \(mX_{b}A_{b}^{-1} \in \mlw^+\). We deduce that \(m_2 = X_b\) or \(m_2 = X_b X_{b'}\) with \(b' = q^{-1}t^{-1}b\). If \(m_2 = X_b X_{b'}\), we see that \(mX_{b'}A_{b'}^{-1}\in\mlw^+\). This implies \(b \in \{qb',tb',q^{-1}t^{-1}b'\} = \{t^{-1}b,q^{-1}b,q^{-2}t^{-2}b\}\), which is obviously impossible. \par
		Finally, since \(mX_{b}A_{b}^{-1} \in \mlw^+\), we have \(\{q^{-1}b,t^{-1}b,qtb\}\subseteq \roots(m_1)\), which shows that \(L(m) \simeq N_{1,1,1}^+(b) \perptimes M\) where \(M\) is \(1\)-finite.
	\end{proof}
	
	\begin{corollary}\label{2 finite presentation}
		Up to degree shifts, a simple module \(V\) in \(\OBorel\) is \(2\)-finite if and only if \(V \simeq N_{1,1,1}^+(u)\perptimes L(m)\) for some \(m \in \mlw^+\) with \(u \notin \roots(m)\). \qed
	\end{corollary}
	
	\section{Skeleton and \(\mathcal{C}_1\)-type subcategories}\label{section skeleton}
	
	We start this section with a technical yet important result, which justifies the focus on a certain skeleton subcategory \(\OZfin\) of \(\Ofin\). In particular, we prove \Cref{intro skeleton}, which is a combination of \Cref{tensor remark}, \Cref{simple tensor blocks} and \Cref{corollary disjoint tensor} of this section. We then introduce the notion of balanced monomials and study its connection to modules in \(\OZfin\). Using the notions developed in the section, we introduce the monoidal category \(\mathcal{C}_1\) which will play an important role in the monoidal categorification of \Cref{section categorification} and \Cref{section graded}.
	
	\begin{definition}
		Let \(u_1,...,u_n \in \mathbb{C}^\times\) and consider the full subcategory \(\OZfin(u_1,...,u_n)\) of \(\Ofin\) consisting of the modules with composition factors isomorphic to degree shifts of \(L(m)\)  with \(m \in  \mlw_1\) such that \(\poles(m)\cup\roots(m) \subseteq \bigcup_{i=1}^n u_iq^\mathbb{Z}t^\mathbb{Z}\). Clearly \(\OZfin(u_1,...,u_n)\) is an abelian length category which is closed under \(\perptimes\) for any \(u_1,...,u_n \in \mathbb{C}^\times\).
	\end{definition}
	\begin{remark}
		It follows from the definition that \(\OZfin(u_1,...,u_n)\) depends only on the classes of \(u_1,...,u_n\) in \(\mathbb{C}^\times/q^\mathbb{Z}t^\mathbb{Z}\). 
	\end{remark}

	\begin{remark}\label{tensor remark}
		The simple \(\pBorel\)-module \(L(x_a)\) is clearly \(1\)-dimensional for any \(a \in \mathbb{C}^\times\), and \(L(x_{a^{-1}})\perptimes L(x_a) \simeq L(1)\). Therefore the tensor product \(L(x_a)\perptimes V\) is simple for any simple \(V \in \Ofin\) (in fact for any simple \(V \in \OBorel\)). 
	\end{remark}
	
	\begin{theorem}\label{simple tensor blocks}
		Let \(V \in \OZfin(u_1,...,u_n)\) and \(W \in \OZfin(v_1,...,v_l)\) be simple modules with \(u_1,...,u_n,v_1,...,v_l \in \mathbb{C}^\times/q^\mathbb{Z}t^\mathbb{Z}\), such that \(u_\alpha \neq v_\beta\) for all \(1\leq \alpha \leq n\) and \(1 \leq \beta \leq l\). Then \(V\perptimes W\) is simple. 
	\end{theorem}
	\begin{proof}
		We will suppose the statement of the theorem is false, and show that this leads to a contradiction. \par
		Assume there are \(m_1\) and \(m_2\) such that \(\poles(m_1)\cup\roots(m_1) \subseteq \bigcup_{\alpha=1}^n u_\alpha q^\mathbb{Z}t^\mathbb{Z}\) and \(\poles(m_2)\cup\roots(m_2) \subseteq \bigcup_{\beta=1}^l v_\beta q^\mathbb{Z}t^\mathbb{Z}\) such that \(L(m_1)\perptimes L(m_2) \not\simeq L(m_1m_2)\). In particular, we can choose \(m_1\) and \(m_2\) for which \(\ftdim(L(m_1)\perptimes L(m_2))\) is minimal. We separate our proof into two cases. \par
		\noindent\underline{Case 1: \(\poles(m_1) , \poles(m_2) \neq \emptyset\)}.
		There is a finite set \(I\), integers \(k_i \in \mathbb{Z}\) and monomials \(m_{(1,i)}\) and \(m_{(2,i)}\) such that \(\poles(m_{(1,i)})\cup\roots(m_{(1,i)}) \subseteq \bigcup_{\alpha=1}^n u_\alpha q^\mathbb{Z}t^\mathbb{Z}\) and  \(\poles(m_{(2,i)})\cup\roots(m_{(2,i)}) \subseteq \bigcup_{\beta=1}^l v_\beta q^\mathbb{Z}t^\mathbb{Z}\), which satisfy
		\begin{align}\label{first decomposition}
			[L(m_1)][L(m_2)]= \sum_{i\in I}\dv^{k_i}[L(m_{(1,i)}m_{(2,i)})].
		\end{align}
		The conditions on \(m_{(1,i)}\) and \(m_{(2,i)}\) follow from \Cref{q-character form}. \par
		Let \(u \in \poles(m_1)\), then by \Cref{lower bound} (and \Cref{q-character form} again) there is some finite set \(J\) of cardinality at least 2, integers \(h_j \in \mathbb{Z}\), and monomials \(m'_{(1,j)}\) with \(\poles(m'_{(1,j)})\cup\roots(m'_{(1,j)}) \subseteq \bigcup_{\alpha=1}^n u_\alpha q^{\mathbb{Z}}t^{\mathbb{Z}}\) for \(j \in J\) such that \([L(m_1)][L(X_u)] = \sum_{j \in J} \dv^{h_j}[L(m'_{(1,j)})]\). Therefore
		\begin{align*}
			[L(m_1)][L(m_2)][L(X_u)] = \sum_{j \in J} \dv^{h_j} [L(m'_{(1,j)})][L(m_2)].
		\end{align*}
		
		Since \(\ftdim(L(m'_{(1,j)})) < \ftdim(L(m_1))\) for all \(j \in J\), the minimality assumption implies that 
		\begin{align*}
			[L(m'_{(1,j)})][L(m_2)] = [L(m'_{(1,j)}m_2)]
		\end{align*} 
		for all \(j \in J\). Together with \eqref{first decomposition}, we obtain
		\begin{align*}
			\sum_{j \in J} \dv^{h_j}[L(m'_{(1,j)}m_2)] = [L(m_1)][L(m_2)][L(X_u)] = \sum_{i\in I} \dv^{k_i} [L(m_{(1,i)}m_{(2,i)})][L(X_u)].
		\end{align*}
		This means that for every \(i\in I\), there exists some \(j \in J\) such that \(L(m_{(1,i)}m_{(2,i)}X_u) \simeq L(m'_{(1,j)}m_2)\). Therefore \(m_{(2,i)} = m_2\) for all \(i \in I\). By a symmetric argument we also obtain \(m_{(1,i)} = m_1\) for all \(i \in I\). Overall, we deduce
		\begin{align*}
			[L(m_1)][L(m_2)]= \sum_{i\in I}\dv^{k_i}[L(m_{1}m_{2})],
		\end{align*}
		which forces \(L(m_1)\perptimes L(m_2) \simeq L(m_{1}m_{2})\). This is a contradiction. \par
		\noindent\underline{Case 2: \(\poles(m_1) = \emptyset\) or \(\poles(m_2) = \emptyset\)}.
		Suppose \(\poles(m_1) = \emptyset\) (the case \(\poles(m_2) = \emptyset\) being symmetric). Then \(m_1 \in \mlw^+\), and we have
		\begin{align*}
			[L(m_2)] \ll  [L(m_1^{-1})]\cdot[L(m_1m_2)],
		\end{align*}
		so
		\begin{align*}
			[L(m_1)]\cdot[L(m_2)] \ll [L(m_1)]\cdot [L(m_1^{-1})]\cdot[L(m_1m_2)] .
		\end{align*}
		By \Cref{q-character form}, we have
		\begin{align*}
			[L(m_1)]\cdot [L(m_1^{-1})]\cdot[L(m_1m_2)] = [L(m_1m_2)]\chi_0^{d(m_1)} + R
		\end{align*} 
		where \(R\) is a (possibly infinite) sum of shifts of simple modules of the form \(L(\tilde{m})\) such that \(\tilde{m} = m_1m_2 \prod_{j=1}^k A_{w_j}^{-1} \) with \(w_j \in \mathbb{C}^\times\) and \(w_1 \in \bigcup_{\alpha=1}^n u_\alpha q^\mathbb{Z}t^\mathbb{Z}\). Since any monomial in \([L(m_1)]\cdot[L(m_2)]\) is of the form \(m_1m_2 \prod_{j=1}^k A_{w_j}^{-1}\) with \(w_j \in \bigcup_{\beta=1}^l v_\beta q^\mathbb{Z}t^\mathbb{Z}\), and since the variables \(A_w^{-1}\) are algebraically independent, we deduce 
		\begin{align*}
			[L(m_1)]\cdot[L(m_2)]  \ll [L(m_1m_2)]\chi_0^{d(m_1)}.
		\end{align*}
		Comparing monomials, we obtain \(L(m_1)\perptimes L(m_2) \simeq L(m_1m_2)\). \par
		We get a contradiction in both cases and the claim of the theorem follows.
	\end{proof}
	
	\begin{lemma}\label{tensor not only finite}
		Let \(L(m_1)\) and \(L(m_2)\) be simple modules in \(\OBorel\), with \(m_1 \in \mlw^+\) and \(m_2 \in \mlw_1\). Assume \(\roots(m_1) \subseteq \bigcup_{\alpha=1}^n u_\alpha q^\mathbb{Z}t^\mathbb{Z}\) and \(\poles(m_2)\cup\roots(m_2) \subseteq \bigcup_{\beta=1}^l v_\beta q^\mathbb{Z}t^\mathbb{Z}\) for \(u_1,...,u_n,v_1,...,v_l \in \mathbb{C}^\times/q^\mathbb{Z}t^\mathbb{Z}\) such that \(u_\alpha \neq v_\beta\) for all \(1\leq \alpha \leq n\) and \(1 \leq \beta \leq l\). \par
		If \(L(m_1m_2)\) is of finite type, then so is \(L(m_2)\), and moreover \(L(m_1)\perptimes L(m_2) \simeq L(m_1m_2)\).  
	\end{lemma}
	\begin{proof}
		The proof in case 2 of the previous theorem gives \([L(m_1)]\cdot[L(m_2)] \ll [L(m_1m_2)]\chi_0^{d(m_1)}\), since we never had finite-type assumptions. In terms of \(q\)-characters as in \Cref{f of qc}, we obtain
		\begin{align}\label{q char compartison}
			m_1\cdot f_{m_2} \cdot \chi_0^{d(m_1)+\max(d(m_2),0)} \ll f_{m_1\cdot m_2}\cdot \chi_0^{d(m_1) + d(m_1\cdot m_2)}.
		\end{align}
		But since \(f_{m_1\cdot m_2}\) is a polynomial, \(f_{m_2}\) also has finitely many monomials appearing in it. Now, according to \Cref{q-character form}, we must have \(f_{m_2} \in m_2\cdot \mathbb{Z}[[\dv^{-1}A_w^{-1} \mid w \in \mathbb{C}^\times]]\). Because the variables \(A_w^{-1}\) are algebraically independent, \(f_{m_2}\) is a polynomial in \(\mathbb{Z}[\mlw][\dv,\dv^{-1}]\). So by \Cref{finite character} \(L(m_2)\) is of finite type. \par
		We can now apply \Cref{simple tensor blocks}, which gives \(L(m_1)\perptimes L(m_2) \simeq L(m_1m_2)\).  
	\end{proof}
	
	\begin{corollary}\label{corollary disjoint tensor}
		Let \(L(m)\) be a simple module in \(\Ofin\) with \(m \in \mlw_1\). Then, up to permutation, there are unique \(m_1,...,m_n \in \mlw_1\) and \(u_1,...,u_n \in \mathbb{C}^\times/q^\mathbb{Z}t^\mathbb{Z}\) such that \(u_i\neq u_j\) for all \(1\leq i<j\leq n\), for which \(L(m_i)\) is in \(\OZfin(u_i)\) and
		\begin{align*}
			L(m) \simeq L(m_1)\perptimes\cdots\perptimes L(m_n).
		\end{align*}
	\end{corollary}
	
	\begin{proof}
		Clearly for any \(m \in \mlw_1\) there are unique \(u_1,...,u_n \in \mathbb{C}^\times/q^\mathbb{Z}t^\mathbb{Z}\) different from each other such that \(m = \prod_{i=1}^n m_i\) with \(\poles(m_i)\cup\roots(m_i) \subseteq u_iq^\mathbb{Z}t^\mathbb{Z}\) for all \(1\leq i \leq n\). We will prove the statement by induction on \(n\), the case \(n=1\) being trivial. \par
		So assume \(n>1\), and set \(m' = \prod_{i=1}^{n-1} m_i\). We will first show that \(L(m')\) and \(L(m_n)\) are both in \(\Ofin\). Indeed, let \(\tilde{m} \in \mlw^+\) be such that \(\roots(\tilde{m}) \subseteq u_nq^\mathbb{Z}t^\mathbb{Z}\) and \(m_n\cdot\tilde{m} \in \mlw^+\). \par
		Since \(L(m\cdot\tilde{m}) = L(m'\cdot m_n\cdot \tilde{m})\) is of finite type, we can apply \Cref{tensor not only finite} to obtain that \(L(m')\) is of finite type. A similar argument shows \(L(m_n)\) is of finite type. In particular, it belongs to \(\OZfin(u_n)\). By induction, \(L(m_i)\) is in \(\OZfin(u_i)\) for all \(1\leq i \leq n\), and \(L(m') \simeq L(m_1)\perptimes\cdots\perptimes L(m_{n-1})\). Clearly \(L(m')\) belongs to \(\OZfin(u_1,...,u_{n-1})\). Now \Cref{simple tensor blocks} yields
		\begin{align*}
			L(m) \simeq L(m')\perptimes L(m_n) \simeq L(m_1)\perptimes\cdots\perptimes L(m_{n}),
		\end{align*}
		which concludes the proof.
	\end{proof}
	
	\Cref{simple tensor blocks}, \Cref{tensor remark} and \Cref{corollary disjoint tensor} suggest that the study of simple objects and their tensor products in \(\Ofin\) reduces to their study in \(\OZfin(u)\) for some \(u \in \mathbb{C}^\times / q^\mathbb{Z}t^{\mathbb{Z}}\). Henceforth we will focus primarily on the category \(\OZfin \coloneq \OZfin(1)\). 
	
	\begin{definition}\label{order and multiplicity}
		Let \(m \in \mlw_1\) be a monomial. We can express it uniquely as \(m = \prod_{u \in \mathbb{C}^\times} X_u^{\mu(u)}\), where \(\mu : \mathbb{C}^\times \rightarrow \mathbb{Z}\) is a set theoretic map which is \(0\) for all but finitely many values of \(\mathbb{C}^\times\). We define the order of \(u \in \mathbb{C}^\times\) in \(m\) to be \(\ord_u(m) \coloneq \mu(u)\). \par
		We let \(\mulpoles(m) = - \sum_{u \in \poles(m)} \ord_u(m) \in \mathbb{Z}_{\geq 0}\) be the number of poles with multiplicity of \(m\).  
	\end{definition}

	\begin{definition}\label{definition-balanced}
		We say that \(m \in \mlw_1\) is balanced if for any \(u \in \poles(m)\):
		\begin{center}
			\begin{enumerate*}[itemjoin={\hspace{2em}}]
				\item \(\displaystyle \sum_{r\in \mathbb{Z}_{\geq 0}} \ord_{q^{-r}u}(m) \geq 0\),
				\item \(\displaystyle \sum_{r\in \mathbb{Z}_{\geq 0}} \ord_{t^{-r}u}(m) \geq 0\),
				\item \(\displaystyle \sum_{r\in \mathbb{Z}_{\geq 0}} \ord_{q^{r}t^{r}u}(m) \geq 0\).
			\end{enumerate*}
		\end{center}
	\end{definition}
	
	\begin{lemma}\label{finite monomial}
		Let \(m \in \mlw_1\) be a monomial such that \(\poles(m)\cup\roots(m) \subseteq q^\mathbb{Z}t^\mathbb{Z}\). If \(\depth(m) < \infty\), then \(m\) is balanced.
	\end{lemma}
	\begin{proof}
		We need to show that if \(\depth(m) < \infty\), then it satisfies the conditions of \Cref{definition-balanced}. Since they are symmetric with respect to \(q\), \(t\), and \(q^{-1}t^{-1}\), it will suffice to show \(m\) satisfies only the first condition, that is, \(\sum_{r\in \mathbb{Z}_{\geq 0}} \ord_{q^{-r}u}(m) \geq 0\) for all \(u \in \poles(m)\). \par
		Assume \(\depth(m)<\infty\) and suppose \(\sum_{r\in \mathbb{Z}_{\geq 0}} \ord_{q^{-r}u}(m) < 0\) for some \(u \in \poles(m)\). Then there exists a pole \(v = q^{a}t^b \in \poles(m)\) with minimal \(a\) such that  \(\sum_{r\in \mathbb{Z}_{\geq 0}} \ord_{q^{-r}v}(m) < 0\). We will show that we can construct a finite depth monomial \(m'\) with \(\depth(m')<\depth(m)\), for which there exists \(v' = q^{a'}t^{b'} \in \poles(m')\) with \(a' < a\) such that \(\sum_{r\in \mathbb{Z}_{\geq 0}} \ord_{q^{-r}v'}(m') < 0\). By recursion, this will show that the depth of \(m\) is infinite, which contradicts our assumption. \par
		Let us write \(\nu_r = \ord_{q^{-r}v}(m)\). We claim that \(\sum_{0\leq r \leq r'}\nu_r < 0\) for all \(r' \in \mathbb{Z}_{\geq 0}\). Suppose otherwise, then there exists a maximal \(r' > 0\) such that \(\sum_{0\leq r \leq r'}\nu_r \geq 0\). This implies \(\nu_{r'+1} < 0\) and \(\sum_{r'+1\leq r}\nu_r < 0\). Consequently, \(q^{-r'-1+a}t^b \in \poles(m)\), which contradicts the minimality of \(v\) with respect to the power in \(q\). \par
		By \Cref{finite depth}, the monomial \(m' = mA_v^{\nu_0}X_v^{-\nu_0}\) satisfies \(\depth(m')<\depth(m)\). Moreover, \(\ord_{q^{-1}v}(m') = \nu_1 + \nu_0 < 0\), so \(v' \coloneq q^{-1}v \in \poles(m')\). Finally 
		\begin{align*}
			\sum_{r\in\mathbb{Z}_{\geq 0}}\ord_{q^{-r}v'}(m') = \ord_{q^{-1}v}(m') + \sum_{r\in\mathbb{Z}_{\geq 2}}\ord_{q^{-r}v}(m) < 0,
		\end{align*}
		as we wanted to show.
	\end{proof}
	
	We would like to consider a \(\mathcal{C}_1\)-type subcategory (in the sense of \cite{HL-2010}) inside the category \(\OZfin\), which is determined by the simple factors of modules. \par
	We define 
	\begin{align*}
		\mathcal{M} \coloneq \left\{X_{q^kt^i}, \frac{X_{q^{k-l}}X_{q^kt^{-1}}X_{q^{k+1}t}}{X_{q^k}} \mid l \in \mathbb{Z}_{\geq 1}, k \in \mathbb{Z}, i \in \{-1,0,1\}\right\}.
	\end{align*}
	We recall the notation \(N_r^+(u) \coloneq N^+_{r,1,1}(u)\) and \(N^+_0(u) \coloneq M^+(u)\), see also \Cref{section ft modules}. Then \(\mathcal{M}\) is the set of all the highest monomials of the simple modules \(N^+_l(q^k)\) and \(M^+(q^kt^i)\) for \(l \in \mathbb{Z}_{\geq 1}\), \(k \in \mathbb{Z}\) and \(i \in \{-1,0,1\}\).
	
	\begin{lemma}\label{balanced}
		Let \(m \in \mlw_1\) be a monomial such that \(\poles(m) \subseteq q^{\mathbb{Z}}\) and \(\roots(m) \subseteq \bigcup_{i\in\{-1,0,1\}}q^\mathbb{Z}t^i\). If \(m\) is balanced, then there are \(m_1,...,m_{n} \in \mathcal{M}\) such that \(m = \prod_{i=1}^{n}m_{i}\).
	\end{lemma}
	
	\begin{proof}
		We prove the statement by induction on \(\mulpoles(m)\), the number of poles with multiplicity of \(m\) (see \Cref{order and multiplicity}). \par
		If \(\poles(m) = \emptyset\), the statement is trivial, so assume otherwise. Write \(m = \prod_{k\in\mathbb{Z}}\prod_{i\in\{-1,0,1\}} X_{q^kt^i}^{\nu_{k,i}}\), where \(\nu_{k,i} \in \mathbb{Z}\) and \(\nu_{k,i} \neq 0\) for finitely many pairs \((k,i)\). 
		Let \(k'\) be minimal such that \(\nu_{k',0} < 0\). The monomial \(m\) being balanced clearly implies \(\nu_{k',-1} \geq -\nu_{k',0}\) and \(\nu_{k'+1,1} \geq -\nu_{k',0}\), and that there exists some \(h<k'\) such that \(\nu_{h,0} > 0\). We construct a new monomial
		\begin{align*}
			m' \coloneq m\cdot \frac{X_{q^{k'}}}{X_{q^{h}}X_{q^{k'}t^{-1}}X_{q^{k'+1}t}},
		\end{align*}
		which is easily verified to be balanced with \(\mulpoles(m') < \mulpoles(m)\). The claim follows.
	\end{proof}
	
	\begin{corollary}\label{balanced is finite}
		Let \(m\in \mlw_1\) be a monomial such that \(\poles(m) \subseteq q^{\mathbb{Z}}\) and \(\roots(m) \subseteq \bigcup_{i\in\{-1,0,1\}}q^\mathbb{Z}t^i\). Then \(L(m)\) is of finite type if and only if \(m\) is a product of monomials in \(\mathcal{M}\).
	\end{corollary}
	
	\begin{proof}
		If \(L(m)\) is of finite type, then \Cref{finite monomial} implies that \(m\) is balanced, and the claim follows from \Cref{balanced}. \par
		Suppose \(m\) is a product of monomials of the form \(\frac{X_{q^{k-l}}X_{q^{k}t^{-1}}X_{q^{k+1}t}}{X_{q^k}}\) and \(X_{t^iq^{k'}}\) for \(k,k' \in \mathbb{Z}\), \(l \in \mathbb{Z}_{\geq 1}\), and \(i \in \{-1,0,1\}\). Then there are \(l_1,...,l_{n} \in \mathbb{Z}_{\geq 1}\), \(p_1,...,p_{n} \in \mathbb{Z}\), and a monomial \(\tilde{m} \in \mlw^+\) with \(\roots(\tilde{m}) \subseteq \bigcup_{i\in\{-1,0,1\}}q^\mathbb{Z}t^i\) such that
		\begin{align*}
			[L(m)] \ll [L(\tilde{m})]\cdot \prod_{i=1}^{n} [N^+_{l_i}(q^{p_i})].
		\end{align*}
		As \(N^+_{l_i}(q^{p_i})\) and \(L(\tilde{m})\) are of finite type, so is \(L(m)\).
	\end{proof}
	
	\begin{remark}
		The assumption that \(\poles(m) \subseteq q^\mathbb{Z}\) and \(\roots(m) \subseteq \bigcup_{i\in\{-1,0,1\}}q^\mathbb{Z}t^i\) plays a central role in the previous proofs, as in general it is not clear if balanced monomials correspond to finite-type simple modules. It would thus be interesting to further study this notion.
	\end{remark}
	
	We let \(\mathcal{M}_1\) be the set of monomials \(m \in \mlw_1\) satisfying \(\poles(m) \subseteq q^\mathbb{Z}\) and \(\roots(m) \subseteq \bigcup_{i\in\{-1,0,1\}}q^\mathbb{Z}t^i\). By \Cref{balanced}, the set of balanced monomials in \(\mathcal{M}_1\) is the submonoid of \(\mlw_1\) generated by \(\mathcal{M}\).

	\begin{definition}
		We let \(\mathcal{C}_1\) be the full subcategory of \(\OZfin\) consisting of modules with composition factors isomorphic to degree shifts of \(L(m)\) with \(m \in \mathcal{M}_1\).
	\end{definition}

	\begin{remark}
		By \Cref{balanced is finite}, a simple module \(L(m)\) in \(\OZfin\) belongs to \(\mathcal{C}_1\) if and only if \(m \in \mathcal{M}_1\) is balanced. 
	\end{remark}
	
	\begin{theorem}
		The category \(\mathcal{C}_1\) is an abelian length category which is closed under the tensor product \(\perptimes\). In particular, it is a monoidal category. 
	\end{theorem}
	
	\begin{proof}
		The category \(\mathcal{C}_1\) is clearly an abelian length category. To show that \(\mathcal{C}_1\) is closed under \(\perptimes\), it is sufficient to show that if \(L(m_1)\) and \(L(m_2)\) are two simple modules in \(\mathcal{C}_1\), then \(L(m_1)\perptimes L(m_2)\) is a module in \(\mathcal{C}_1\). From \Cref{balanced is finite}, we see that there are \(l_1,...,l_{n} \in \mathbb{Z}_{\geq 0}\), \(p_1,...,p_{n} \in \mathbb{Z}\), and a monomial \(\tilde{m} \in \mlw^+\) with \(\roots(\tilde{m}) \subseteq \bigcup_{i\in\{-1,0,1\}}q^\mathbb{Z}t^i\) such that
		\begin{align*}
			\ftqc(L(m_1)\perptimes L(m_2)) \ll \ftqc(L(\tilde{m}))\cdot \prod_{i=1}^{n} \ftqc(N^+_{l_i}(q^{p_i})).
		\end{align*}
		In particular, using \Cref{string-formula}, every monomial \(m\) that appears in \(\ftqc(L(m_1)\perptimes L(m_2))\) satisfies  \(\poles(m) \subseteq q^\mathbb{Z}\) and \(\roots(m) \subseteq \bigcup_{i\in\{-1,0,1\}}q^\mathbb{Z}t^i\), hence \(L(m_1)\perptimes L(m_2)\) belongs to \(\mathcal{C}_1\).
	\end{proof}
	
	\begin{remark}\label{important remark}
		We note that the modules in \(\mathcal{C}_1\) are graded with respect to the principal degree, and that tensoring with the simple module \(\dv L(1)\) corresponds to a positive degree shift. Similarly tensoring with the module \(\dv^{-1} L(1)\) corresponds to a negative degree shift. Denote by \(\dv^\pm \coloneq [\dv^\pm L(1)]\). Then we have an embedding of \(\mathbb{Z}[\dv,\dv^{-1}]\) into \(K_0(\mathcal{C}_1)\). By abuse of notation, from now on we will denote the usual Grothendieck ring of \(\mathcal{C}_1\) by \(K_0^\mathbb{Z}(\mathcal{C}_1)\), and we will let \(K_0(\mathcal{C}_1) \coloneq K_0^\mathbb{Z}(\mathcal{C}_1)/(\dv - 1)\) denote the ungraded Grothendieck ring. \par
		We further remark that the injective ring homomorphism \(\ftqc : K_0^\mathbb{Z}(\mathcal{C}_1) \rightarrow \mathbb{Z}[\mlw][\dv,\dv^{-1}]\) descends to a well defined injective ring homomorphism
		\(\ftqc : K_0(\mathcal{C}_1) \rightarrow \mathbb{Z}[\mlw]\), and that \(\ftdim\) is still well defined for classes in \(K_0(\mathcal{C}_1)\).
	\end{remark}
	\begin{remark}\label{integral}
		The injective ring homomorphisms \(\ftqc : K_0^\mathbb{Z}(\mathcal{C}_1) \rightarrow \mathbb{Z}[\mlw][\dv,\dv^{-1}]\) and \(\ftqc : K_0(\mathcal{C}_1) \rightarrow \mathbb{Z}[\mlw]\) show that \(K_0^\mathbb{Z}(\mathcal{C}_1)\) and \(K_0(\mathcal{C}_1)\) are integral domains. 
	\end{remark}
	
	\section{Monoidal categorification}\label{section categorification}
	
	In this section, we introduce the quiver \(\Gamma_1\) and its associated cluster algebra \(\mathcal{A}\). We show that the (ungraded) Grothendieck ring \(K_0(\mathcal{C}_1)\) is isomorphic to \(\mathcal{A}\). We then show that, under this isomorphism, the cluster monomials are the classes of simple modules in \(\mathcal{C}_1\). Consequently, we establish \Cref{intro cat} which says that \(\mathcal{C}_1\) is a strong monoidal categorification of \(\mathcal{A}\), which is \Cref{categorification} of this section. 
	
	We assume familiarity with cluster algebras and refer the reader to \cite{Williams-cluster} for a detailed introduction. 
	
	Consider the quiver \(\Gamma_\infty\) with vertex set \(\mathbb{Z}^2\), and an arrow from \((a,b)\) to \((a',b')\) if and only if \(q^{a'-a}t^{b'-b} \in \{q_1,q_2,q_3\}\).
	
	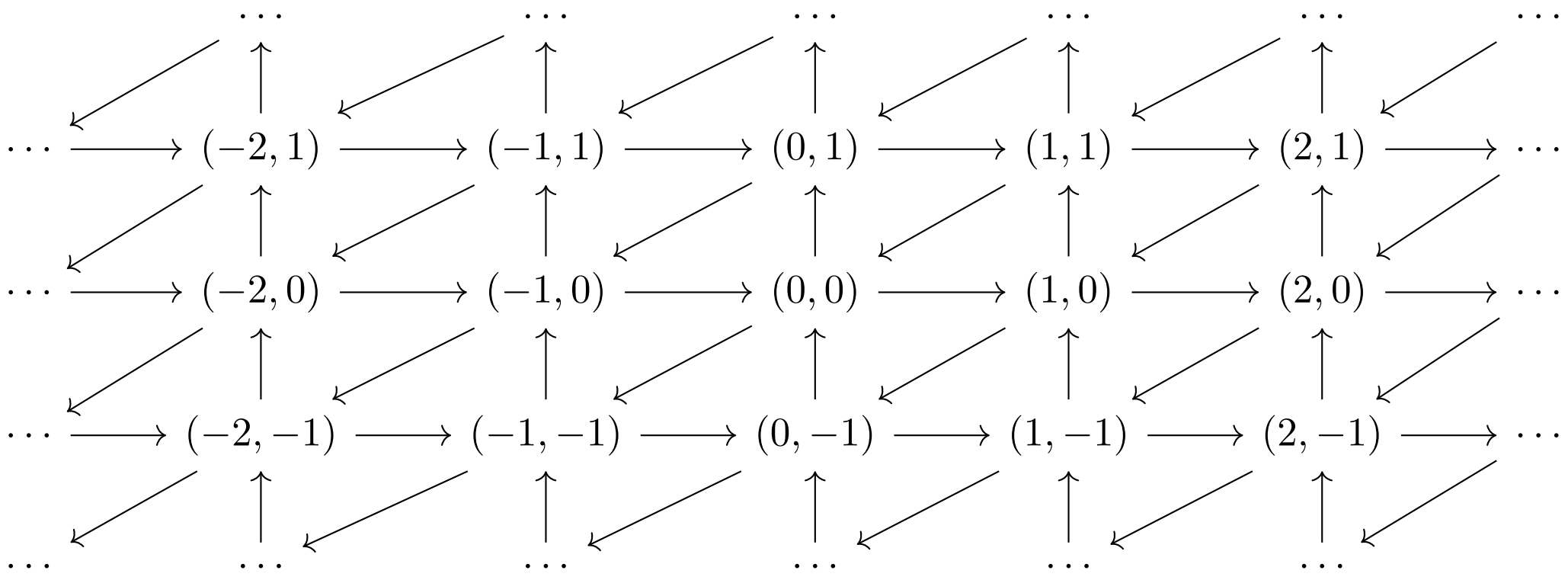
\begin{figure}[ht]
	\begin{center}
		\begin{tikzcd}
			& \cdots & \cdots & \cdots & \cdots & \cdots & \cdots \\
			\cdots & {(-2,1)} & {(-1,1)} & {(0,1)} & {(1,1)} & {(2,1)} & \cdots \\
			\cdots & {(-2,0)} & {(-1,0)} & {(0,0)} & {(1,0)} & {(2,0)} & \cdots \\
			\cdots & {(-2,-1)} & {(-1,-1)} & {(0,-1)} & {(1,-1)} & {(2,-1)} & \cdots \\
			\cdots & \cdots & \cdots & \cdots & \cdots & \cdots
			\arrow[from=1-2, to=2-1]
			\arrow[from=1-3, to=2-2]
			\arrow[from=1-4, to=2-3]
			\arrow[from=1-5, to=2-4]
			\arrow[from=1-6, to=2-5]
			\arrow[from=1-7, to=2-6]
			\arrow[from=2-1, to=2-2]
			\arrow[from=2-2, to=1-2]
			\arrow[from=2-2, to=2-3]
			\arrow[from=2-2, to=3-1]
			\arrow[from=2-3, to=1-3]
			\arrow[from=2-3, to=2-4]
			\arrow[from=2-3, to=3-2]
			\arrow[from=2-4, to=1-4]
			\arrow[from=2-4, to=2-5]
			\arrow[from=2-4, to=3-3]
			\arrow[from=2-5, to=1-5]
			\arrow[from=2-5, to=2-6]
			\arrow[from=2-5, to=3-4]
			\arrow[from=2-6, to=1-6]
			\arrow[from=2-6, to=2-7]
			\arrow[from=2-6, to=3-5]
			\arrow[from=2-7, to=3-6]
			\arrow[from=3-1, to=3-2]
			\arrow[from=3-2, to=2-2]
			\arrow[from=3-2, to=3-3]
			\arrow[from=3-2, to=4-1]
			\arrow[from=3-3, to=2-3]
			\arrow[from=3-3, to=3-4]
			\arrow[from=3-3, to=4-2]
			\arrow[from=3-4, to=2-4]
			\arrow[from=3-4, to=3-5]
			\arrow[from=3-4, to=4-3]
			\arrow[from=3-5, to=2-5]
			\arrow[from=3-5, to=3-6]
			\arrow[from=3-5, to=4-4]
			\arrow[from=3-6, to=2-6]
			\arrow[from=3-6, to=3-7]
			\arrow[from=3-6, to=4-5]
			\arrow[from=3-7, to=4-6]
			\arrow[from=4-1, to=4-2]
			\arrow[from=4-2, to=3-2]
			\arrow[from=4-2, to=4-3]
			\arrow[from=4-2, to=5-1]
			\arrow[from=4-3, to=3-3]
			\arrow[from=4-3, to=4-4]
			\arrow[from=4-3, to=5-2]
			\arrow[from=4-4, to=3-4]
			\arrow[from=4-4, to=4-5]
			\arrow[from=4-4, to=5-3]
			\arrow[from=4-5, to=3-5]
			\arrow[from=4-5, to=4-6]
			\arrow[from=4-5, to=5-4]
			\arrow[from=4-6, to=3-6]
			\arrow[from=4-6, to=4-7]
			\arrow[from=4-6, to=5-5]
			\arrow[from=4-7, to=5-6]
			\arrow[from=5-2, to=4-2]
			\arrow[from=5-3, to=4-3]
			\arrow[from=5-4, to=4-4]
			\arrow[from=5-5, to=4-5]
			\arrow[from=5-6, to=4-6]
		\end{tikzcd}
	\end{center}
	\caption{The quiver \(\Gamma_\infty\).}
	\end{figure}
	
	\begin{remark}\label{conjecture fix}
	In \cite[Conjecture 4.22]{FJMM}, the authors conjecture that the category \(\OZfin\) provides a monoidal categorification for a slightly different quiver than \(\Gamma_\infty\). We note that their proposed quiver has redundancies, for example, the initial cluster variables appear multiple times within the initial quiver. One may view \(\Gamma_\infty\) as a modification of their quiver that eliminates these redundancies.
	\end{remark}
	
	We assign to the vertex \((a,b)\) the initial cluster variable \([M^+(q^at^b)]\). Then \Cref{first step} shows that the first step mutation at the vertex \((a,b)\) gives the class \([N^+_1(q^at^b)]\). Let us fix a vertex \((a,b)\). We can interpret \Cref{exchange-relations} as an exchange relation, and it is easy to show by induction that the class obtained by the sequence of mutations at \((a,b)\), \((a+1,b)\),..., \((a+n,b)\) is \([N^+_{n+1}(q^{a+n}t^b)]\). It is thus tempting to restrict our attention to a ``string'' subquiver of \(\Gamma_\infty\). 
	
	\begin{definition}
		Let \(\Gamma_1\) be the subquiver of \(\Gamma_\infty\) containing all vertices of the form \((a,b)\) with \(a\in\mathbb{Z}\) and \(b \in \{-1,0,1\}\). The vertices \((a,\pm 1)\) are declared frozen for all \(a \in \mathbb{Z}\). The arrows in \(\Gamma_1\) are those supported on at least one non frozen vertex.
	\end{definition}
	
	\begin{figure}[ht]
	\begin{center}
		\begin{tikzcd}
			\cdots & {\fbox{(-2,1)}} & {\fbox{(-1,1)}} & {\fbox{(0,1)}} & {\fbox{(1,1)}} & {\fbox{(2,1)}} & \cdots \\
			\cdots & {(-2,0)} & {(-1,0)} & {(0,0)} & {(1,0)} & {(2,0)} & \cdots \\
			\cdots & {\fbox{(-2,-1)}} & {\fbox{(-1,-1)}} & {\fbox{(0,-1)}} & {\fbox{(1,-1)}} & {\fbox{(2,-1)}} & \cdots
			\arrow[from=1-2, to=2-1]
			\arrow[from=1-3, to=2-2]
			\arrow[from=1-4, to=2-3]
			\arrow[from=1-5, to=2-4]
			\arrow[from=1-6, to=2-5]
			\arrow[from=1-7, to=2-6]
			\arrow[from=2-1, to=2-2]
			\arrow[from=2-2, to=1-2]
			\arrow[from=2-2, to=2-3]
			\arrow[from=2-2, to=3-1]
			\arrow[from=2-3, to=1-3]
			\arrow[from=2-3, to=2-4]
			\arrow[from=2-3, to=3-2]
			\arrow[from=3-3, to=2-3]
			\arrow[from=2-4, to=1-4]
			\arrow[from=2-4, to=2-5]
			\arrow[from=2-4, to=3-3]
			\arrow[from=2-5, to=1-5]
			\arrow[from=2-5, to=2-6]
			\arrow[from=2-5, to=3-4]
			\arrow[from=2-6, to=1-6]
			\arrow[from=2-6, to=2-7]
			\arrow[from=2-6, to=3-5]
			\arrow[from=2-7, to=3-6]
			\arrow[from=3-2, to=2-2]
			\arrow[from=3-4, to=2-4]
			\arrow[from=3-5, to=2-5]
			\arrow[from=3-6, to=2-6]
		\end{tikzcd}
	\end{center}
	\caption{The quiver \(\Gamma_1\), the square vertices are frozen.}\label{figure gamma1}
	\end{figure}
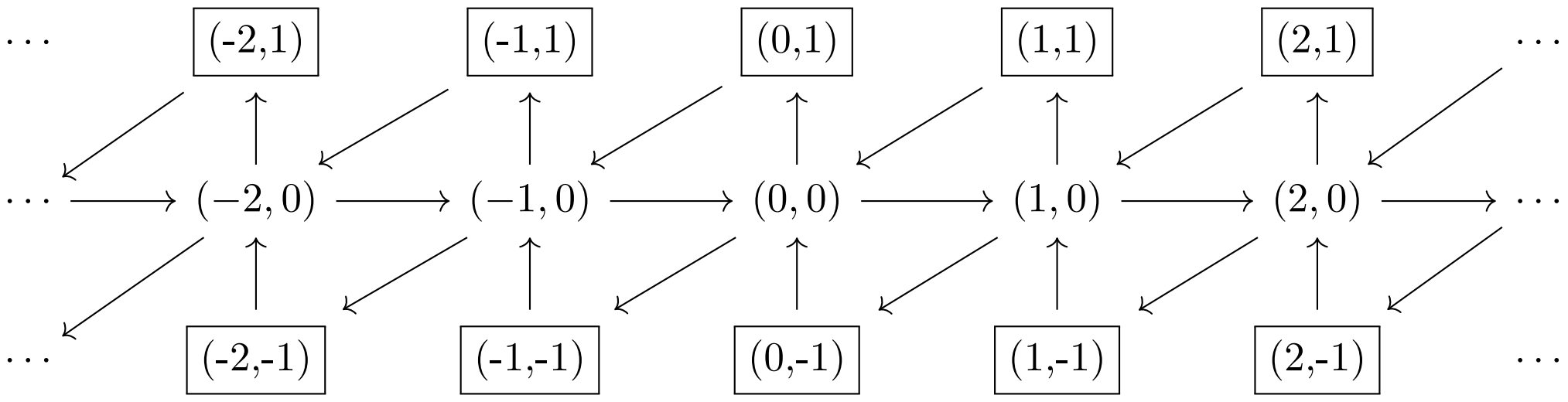
	
	We associate to the vertex \((a,b)\) the formal variable \(Y_{(a,b)}\) and consider the associated cluster algebra \(\mathcal{A}\) over \(\mathbb{Z}\). The rest of this section is devoted to the proof of the following theorem. 
	
	\begin{theorem}\label{categorification}
		The category \(\mathcal{C}_1\) is a monoidal categorification of the cluster algebra \(\mathcal{A}\). Namely, there is a ring isomorphism \(\theta : \mathcal{A} \rightarrow K_0(\mathcal{C}_1) \) which satisfies the following properties.
		\begin{enumerate}
			\item The isomorphism \(\theta\) maps \(Y_{(a,b)}\) to \([M^+(q^at^b)]\) for all \(a \in \mathbb{Z}\) and \(b \in \{-1,0,1\}\).
			\item Cluster monomials are classes of simple objects.
			\item Any class of a simple object in \(\mathcal{C}_1\) is a cluster monomial. 
		\end{enumerate}
	\end{theorem}
	
\begin{figure}[ht]
		\begin{center}
			\def\svgwidth{0.73\textwidth}
			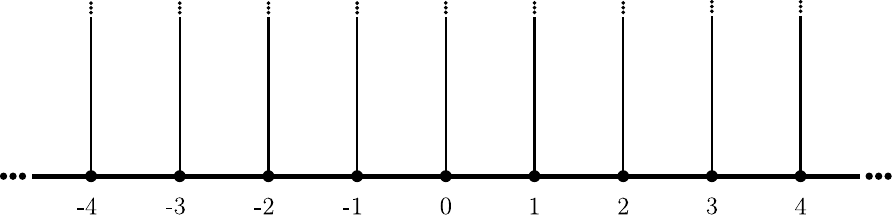
		\end{center}
		\caption{The initial triangulation of the strip \(\mathcal{S}\), consisting of the arcs \((a,\infty)\) with \(a \in \mathbb{Z}\).}
		\label{initial triangulation}
	\end{figure}

	The mutable part of the cluster algebra \(\mathcal{A}\) admits a geometric model, which will be a helpful tool in proving the existence of the isomorphism \(\theta\). See \cite{FST,CanakciFelikson} for further details. Consider an infinite strip \(\mathcal{S}\) with boundaries, such that one boundary component is marked by the integers and the other boundary component is marked with one point, which we denote by \(\infty\). In our diagrams, we think of \(\infty\) as being very far from the other boundary component, see for example \Cref{initial triangulation}. Arcs in \(\mathcal{S}\) are either pairs \((a,b) \in \mathbb{Z}^2\) with \(b-a \geq 2\) or pairs of the form \((a,\infty)\) with \(a \in \mathbb{Z}\). The mutable part of the initial quiver \(\Gamma_1\) corresponds to the triangulation of the strip which consists of the arcs \((a,\infty)\) with \(a \in \mathbb{Z}\). 
	
	\begin{lemma}
		There is a bijection between the arcs in \(\mathcal{S}\) and the non-frozen cluster variables of \(\mathcal{A}\), such that the arc \((a,\infty)\) corresponds to the variable \(Y_{(a,0)}\) and flips correspond to mutations. Under this bijection, a collection of cluster variables belong to a common cluster if and only if their corresponding arcs do not intersect. \qed
	\end{lemma}
	
	\begin{lemma}\label{arc-bijection}
		Consider the initial triangulation of \(\mathcal{S}\) which consists of all the arcs \((a,\infty)\) with \(a \in \mathbb{Z}\). The sequence of mutations at the arcs \((a,\infty)\), \((a+1,\infty)\),...,\((a+n,\infty)\) yields the triangulation which consists of the arcs \((b,\infty)\) for \(b \in \mathbb{Z} \setminus \{a,...,a+n\}\), and the arcs \((a-1,a+k+1)\) for all \(0\leq k\leq n\). \qed
	\end{lemma}

	\begin{figure}[ht]
		\begin{center}
			\def\svgwidth{0.73\textwidth}
			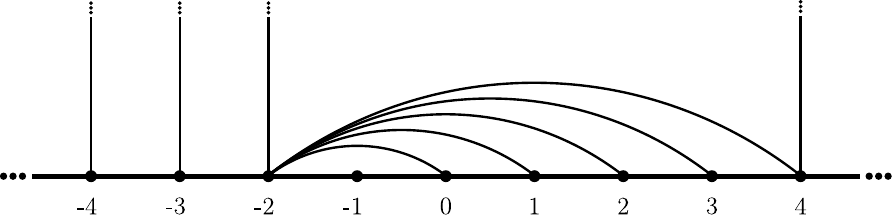
		\end{center}
		\caption{The triangulation of \(\mathcal{S}\) obtained from the initial one by mutating at the arcs \((-1,\infty)\), \((0,\infty)\), \((1,\infty)\), \((2,\infty)\), \((3,\infty)\) in consecutive order.}
	\end{figure}	
	
	As an immediate corollary, we obtain:
	
	\begin{corollary}
		Every non-initial cluster variable of \(\mathcal{A}\) is obtained from the initial seed by a mutation sequence of the form \((a,0)\),\((a+1,0)\),...,\((a+n,0)\) for some \(a \in \mathbb{Z}\) and \(n \in \mathbb{Z}_{\geq0}\).
	\end{corollary}

	Together with the discussion at the beginning of the section, we obtain:
		
	\begin{proposition}\label{cluster homorphism}
		There exists an injective ring homomorphism \(\theta : \mathcal{A} \rightarrow K_0(\mathcal{C}_1)\) such that 
		\begin{align*}
			\theta(Y_{(a,b)}) = [M^+(q^at^b)].
		\end{align*}
	\end{proposition}

	\begin{proof}
		We can realize the algebra \(\mathcal{A}\) as a subalgebra of \(\mathcal{L} = \mathbb{Z}[\mlw]\), by identifying \(Y_{(a,b)}\) with \(X_{q^at^b} \in \mathcal{L}\). We remark that \(K_0(\mathcal{C}_1)\) also embeds into \(\mathcal{L}\) under the homomorphism \(\ftqc\) (see \Cref{important remark}). \par
		In this setup, the statement of the proposition amounts to showing that the image of \(\mathcal{A}\) lies in \(\ftqc(K_0(\mathcal{C}_1))\). But this is clear, because every cluster variable of \(\mathcal{A}\) is obtained from the initial seed by a sequence of mutations of the form \((a,0)\),\((a+1,0)\),...,\((a+n,0)\) for some \(a \in \mathbb{Z}\) and \(n \in \mathbb{Z}_{\geq0}\), and we have seen that this coincides with \(\ftqc(N^+_{n+1}(q^{a+n}))\). 
	\end{proof}
	
	From now on, we will implicitly identify the cluster algebra \(\mathcal{A}\) with its image under \(\theta\). 
	
	\begin{remark}\label{compatibility}
		We recall the notation \(N^+_0(q^k) \coloneq M^+(q^k)\).
		The correspondence between arcs in \(\mathcal{S}\) and non-frozen cluster variables reads as
		\begin{align*}
			(a,\infty) \dashrightarrow [N^+_0(q^a)] \qquad \qquad \text{ and } \qquad \qquad (a,b+1) \dashrightarrow [N^+_{b-a}(q^{b})],
		\end{align*} 
		for \(a \in \mathbb{Z}\) and \(b \in \mathbb{Z}\) such that \(a<b\). In particular, we see that two cluster variables \([N^+_{l_1}(q^{k_1})]\) and \([N^+_{l_2}(q^{k_2})]\) with \(l_1 \leq l_2\) do not belong to a common cluster if and only if one of the following holds:
		\begin{enumerate}
			\item \(0 = l_1 < l_2\) and \(k_2-l_2 < k_1 < k_2+1\),
			\item \(l_1 \neq 0\) and \(k_2-l_2 < k_1-l_1 < k_2+1 < k_1 + 1\),
			\item \(l_1 \neq 0\) and \(k_1 -l_1 < k_2-l_2 < k_1+1 < k_2 + 1\).
		\end{enumerate}
		From this description, it follows that if \(m\) and \(m'\) are monomials such that \([L(m)]\) and \([L(m')]\) are compatible cluster variables, then \(\poles(m)\cap\roots(m') = \emptyset\) and \(\poles(m')\cap\roots(m) = \emptyset\).
	\end{remark}
	
	\begin{figure}[ht]
		\begin{center}
			\begin{tikzcd}[sep=scriptsize]
				\cdots & {\fbox{$[M^+(q^{-1}t)]$}} & {\fbox{$[M^+(t)]$}} & {\fbox{$[M^+(qt)]$}} & {\fbox{$[M^+(q^{2}t)]$}} & \cdots \\
				\cdots & {[M^+(q^{-1})]} & {[M^+(1)]} & {[M^+(q)]} & {[M^+(q^{2})]} & \cdots \\
				\cdots & {\fbox{$[M^+(q^{-1}t^{-1})]$}} & {\fbox{$[M^+(t^{-1})]$}} & {\fbox{$[M^+(qt^{-1})]$}} & {\fbox{$[M^+(q^{2}t^{-1})]$}} & \cdots
				\arrow[from=1-2, to=2-1]
				\arrow[from=1-3, to=2-2]
				\arrow[from=1-4, to=2-3]
				\arrow[from=1-5, to=2-4]
				\arrow[from=1-6, to=2-5]
				\arrow[from=2-1, to=2-2]
				\arrow[from=2-2, to=1-2]
				\arrow[from=2-2, to=2-3]
				\arrow[from=2-2, to=3-1]
				\arrow[from=2-3, to=1-3]
				\arrow[from=2-3, to=2-4]
				\arrow[from=2-3, to=3-2]
				\arrow[from=2-4, to=1-4]
				\arrow[from=2-4, to=2-5]
				\arrow[from=2-4, to=3-3]
				\arrow[from=2-5, to=1-5]
				\arrow[from=2-5, to=2-6]
				\arrow[from=2-5, to=3-4]
				\arrow[from=2-6, to=3-5]
				\arrow[from=3-2, to=2-2]
				\arrow[from=3-3, to=2-3]
				\arrow[from=3-4, to=2-4]
				\arrow[from=3-5, to=2-5]
			\end{tikzcd}
		\end{center}
		\vspace{0.6cm}
		\begin{center}
			\begin{tikzcd}[sep=scriptsize]
				\cdots & {\fbox{$[M^+(q^{-1}t)]$}} & {\fbox{$[M^+(t)]$}} & {\fbox{$[M^+(qt)]$}} & {\fbox{$[M^+(q^{2}t)]$}} & \cdots \\
				\cdots & {[M^+(q^{-1})]} & {[N^+_1(1)]} & {[M^+(q)]} & {[M^+(q^{2})]} & \cdots \\
				\cdots & {\fbox{$[M^+(q^{-1}t^{-1})]$}} & {\fbox{$[M^+(t^{-1})]$}} & {\fbox{$[M^+(qt^{-1})]$}} & {\fbox{$[M^+(q^{2}t^{-1})]$}} & \cdots
				\arrow[from=1-2, to=2-1]
				\arrow[from=1-3, to=2-3]
				\arrow[from=1-5, to=2-4]
				\arrow[from=1-6, to=2-5]
				\arrow[from=2-1, to=2-2]
				\arrow[from=2-2, to=1-2]
				\arrow[bend left = 17, from=2-2, to=2-4]
				\arrow[from=2-2, to=3-1]
				\arrow[from=2-3, to=1-4]
				\arrow[from=2-3, to=2-2]
				\arrow[from=2-3, to=3-3]
				\arrow[from=2-4, to=2-3]
				\arrow[from=2-4, to=2-5]
				\arrow[from=2-5, to=1-5]
				\arrow[from=2-5, to=2-6]
				\arrow[from=2-5, to=3-4]
				\arrow[from=2-6, to=3-5]
				\arrow[from=3-2, to=2-3]
				\arrow[from=3-4, to=2-4]
				\arrow[from=3-5, to=2-5]
			\end{tikzcd}
		\end{center}
		\vspace{0.6cm}
		\begin{center}
			\begin{tikzcd}[sep=scriptsize]
				\cdots & {\fbox{$[M^+(q^{-1}t)]$}} & {\fbox{$[M^+(t)]$}} & {\fbox{$[M^+(qt)]$}} & {\fbox{$[M^+(q^{2}t)]$}} & \cdots \\
				\cdots & {[M^+(q^{-1})]} & {[N^+_1(1)]} & {[N^+_2(q)]} & {[M^+(q^{2})]} & \cdots \\
				\cdots & {\fbox{$[M^+(q^{-1}t^{-1})]$}} & {\fbox{$[M^+(t^{-1})]$}} & {\fbox{$[M^+(qt^{-1})]$}} & {\fbox{$[M^+(q^{2}t^{-1})]$}} & \cdots
				\arrow[from=1-2, to=2-1]
				\arrow[from=1-3, to=2-3]
				\arrow[from=1-6, to=2-5]
				\arrow[from=2-1, to=2-2]
				\arrow[from=2-2, to=1-2]
				\arrow[from=2-2, to=3-1]
				\arrow[from=2-3, to=1-4]
				\arrow[from=2-3, to=2-4]
				\arrow[from=2-3, to=3-3]
				\arrow[from=2-4, to=1-5]
				\arrow[bend left = 17, from=2-4, to=2-2]
				\arrow[from=2-4, to=3-4]
				\arrow[bend left = 12, from=2-2, to=2-5]
				\arrow[from=1-5, to=2-3]
				\arrow[from=2-5, to=2-4]
				\arrow[from=2-5, to=2-6]
				\arrow[from=2-6, to=3-5]
				\arrow[from=3-2, to=2-3]
				\arrow[from=3-4, to=2-3]
				\arrow[from=3-5, to=2-5]
			\end{tikzcd}
		\end{center}
		\caption{From top to bottom, the initial seed of \(\mathcal{A}\), the seed obtained by mutation at \((0,0)\), and the seed obtained by one more mutation at \((1,0)\).}
	\end{figure}
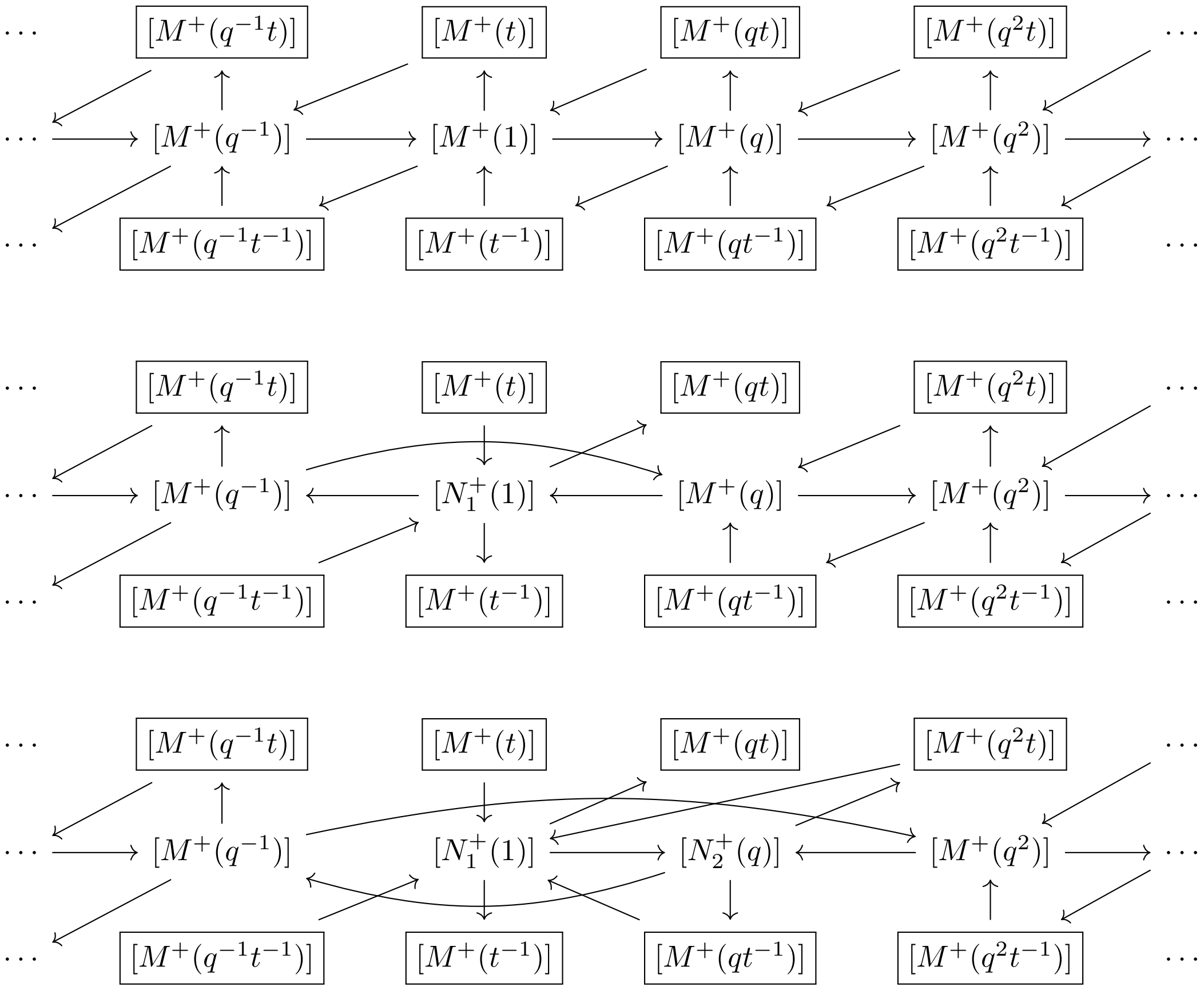
	
	\begin{lemma}\label{type-A-magic}
		In the cluster algebra \(\mathcal{A}\), the cluster monomials form a \(\mathbb{Z}\)-basis with non-negative structure constants.  
	\end{lemma}
	\begin{proof}
		The cluster algebra \(\mathcal{A}\) is an increasing union of cluster algebras of finite type \(A\), so the result follows from the corresponding statement for cluster algebras of type \(A\). This appears in many different places in the literature, see for example \cite[Theorem 1.1]{DupontThomas}.
	\end{proof}
	
	\begin{lemma}\label{uniqueness}
		Let \(m\) be a balanced monomial in \(\mathcal{M}_1\). Then there is at most one factorization \(m = m_1\cdots m_n\) with \(m_1,...,m_n \in \mathcal{M}_1\) such that \([L(m_1)],...,[L(m_n)]\) are cluster variables belonging to a common cluster. 
	\end{lemma}
	\begin{proof}
		We prove the statement by induction on \(\mulpoles(m)\) (see \Cref{order and multiplicity}). \par
		If \(\poles(m) = \emptyset\), then \(m \in \mlw^+\) and \(L(m)\) is a \(1\)-finite module, and the statement follows from the discussion on \(1\)-finite modules in \Cref{section ft modules}. The corresponding cluster variables are initial. \par
		Suppose \(m\) has at least one pole. Let \(k \in \mathbb{Z}\) be the minimal integer such that \(q^k \in \poles(m)\). Then \(m\) must admit a factorization \(m = m'_l\cdot m''_l\) such that \(m'_l =  \frac{X_{q^{k-l}}X_{q^kt^{-1}}X_{q^{k+1}t}}{X_{q^k}}\) for some \(l \in \mathbb{Z}_{\geq 1}\), and \(\mulpoles(m''_l) < \mulpoles(m)\). Let \(l'\) be minimal such that \(m'_{l'}\) is a factor of \(m\) in the above sense. This in particular means that \(\ord_{q^{k-l'}}(m) > 0\). \par 
		Now suppose \(m=m_1\cdots m_n\) is such that \([L(m_1)],...,[L(m_n)]\) are cluster variables belonging to a common cluster. We claim that \(m_i = m_{l'}'\) for at least one \(1 \leq i \leq n\). \par
		Indeed, suppose \(m_i \neq m_{l'}'\) for all \(1 \leq i \leq n\), then it follows that \(m_i = m_{l}'\) for some \(l > l'\) and \(1 \leq i \leq n\). 
		As \(\ord_{q^{k-l'}}(m) > 0\), we must have \(m_j = X_{q^{k-l'}}\) or 
		\(m_j = \frac{X_{q^{k-l'}}X_{q^{k'}t^{-1}}X_{q^{k'+1}t}}{X_{q^{k'}}}\) for some \(1\leq j \leq n\) and some \(k < k'\). By \Cref{compatibility}, the cluster variables \([L(m_i)]\) (which is \([N^+_l(q^k)]\)) and \([L(m_j)]\) (which is \([N^+_0(q^{k-l'})]\) or \([N^+_{k'-k+l'}(q^{k'})]\)) do not belong to a common cluster. \par
		This is of course a contradiction, so \(m_i = m_{l'}'\) for at least one \(1 \leq i \leq n\). By induction hypothesis, \(m''_{l'}\) has at most one factorization into monomials that correspond to cluster variables that belong to a common cluster. The claim follows.   
	\end{proof}

	\begin{lemma}\label{cluster monomial bijection}
		There exists a bijection 
		\begin{align*}
			C :  \{\text{balanced monomials in } \mathcal{M}_1\} \xlongrightarrow{\sim} \{\text{cluster monomials in } \mathcal{A}\}
		\end{align*}
		such that the highest monomial of \(C(m)\) is \(m\).
	\end{lemma}
	
	\begin{proof}
		Let \(m\) be a balanced monomial in \(\mathcal{M}_1\). Then according to \Cref{balanced}, there are monomials \(m_1,...,m_n \in \mathcal{M}\) such that \(m = m_1\cdots m_n\). Moreover, \([L(m_i)]\) is a cluster variable for any \(1\leq i \leq n\). By \Cref{type-A-magic}, we can express the product of cluster variables  \([L(m_1)]\cdots [L(m_n)]\) as a positive sum of cluster monomials \(\sum_{i=1}^k[M_i]\) in a unique way. \par
		Since the monomial \(m\) appears with multiplicity one in the finite-type \(q\)-character of the product \([L(m_1)]\cdots [L(m_n)]\), it will appear in the finite-type \(q\)-character of exactly one of the cluster monomials \([M_1],...,[M_k]\), which we assume without loss of generality is \([M_1]\). Moreover, \(m\) must be the highest monomial in the finite-type \(q\)-character of \([M_1]\). We set \(C(m) = [M_1]\). \par
		Thanks to \Cref{uniqueness}, this gives rise to a well defined injective map \(C\). \par
		To prove surjectivity, let \([M]\) be a cluster monomial, and let \(m\) be the unique highest monomial in its finite-type \(q\)-character. Then \(C(m) = [M]\).
	\end{proof}
	
	\begin{corollary}\label{simples are almost clusters}
		For any simple module \(L(m)\) in \(\mathcal{C}_1\), the class \(C(m)\) is the unique cluster monomial such that \(L(m)\) and \(C(m)\) share a common highest monomial \(m\) and \([L(m)] \ll C(m)\).
	\end{corollary}
	\begin{proof}
		This is immediate from \Cref{cluster monomial bijection}.
	\end{proof}
	
	\begin{algorithm}\label{algorithm}
		\Cref{uniqueness,cluster monomial bijection} in fact give us a recursive algorithm to factor a cluster monomial uniquely into a product of cluster variables which belong to a common cluster. \par
		Let \(C(m)\) be a cluster monomial, and write \(m = \prod_{k\in\mathbb{Z}}\prod_{i\in\{-1,0,1\}} X_{q^kt^i}^{\nu_{k,i}}\), where \(\nu_{k,i} \in \mathbb{Z}\) and \(\nu_{k,i} \neq 0\) for finitely many pairs \((k,i)\). If \(\nu_{k,i} \geq 0\) for all pairs \((k,i)\), the decomposition is clear. \par
		Otherwise, let \(k\) be minimal such that \(\nu_{k,0} < 0\), and let \(l < k\) be maximal such that \(\nu_{l,0} > 0\). Then \(C(m) = C(m')\cdot [N^+_{k-l}(q^k)]\) where \(m' = m \frac{X_{q^k}}{X_{q^{l}}X_{t^{-1}q^k}X_{tq^{k+1}}}\). Now apply the algorithm for \(C(m')\). The algorithm will stop after \(\mulpoles(m)+1 < \infty\) many steps.
	\end{algorithm}
	
	\begin{remark}\label{no-root-cancellation}
		As in \Cref{compatibility}, \Cref{algorithm} shows, in particular, that there is no root cancellation between cluster variables in a given cluster monomial. Therefore if \(C(m)\) and \(C(m')\) are two cluster monomials such that \(C(m)\cdot C(m')\) is a cluster monomial, we must have \(\roots(m) \cap \poles(m') = \emptyset\) and \(\roots(m') \cap \poles(m) = \emptyset\). In the case \(m=m'\), we clearly have \(\roots(m)\cap \poles(m) = \emptyset\), which is consistent with the fact that \(C(m)\cdot C(m)\) is a cluster monomial for any balanced monomial \(m \in \mathcal{M}_1\).
	\end{remark}
	
	\begin{remark}\label{reinterpretation}
		Let \(m\) be a balanced monomial in \(\mathcal{M}_1\), and let \(q^k \in \poles(m)\). Consider the function \(g : \mathbb{Z}_{\geq 0} \rightarrow \mathbb{Z}\) given by 
		\begin{align*}
			g(s) = \sum_{i=0}^{s} \ord_{q^{k-i}}(m).
		\end{align*}
		Following the algorithm, we see that \([N^+_{l}(q^k)]\) appears in the factorization of \(C(m)\) for some \(l \in \mathbb{Z}_{\geq 1}\) if and only if one of the following holds:
		\begin{enumerate}
			\item \(g(s) < g(l) < 0\) for all \(s < l\). 
			\item \(l \in \mathbb{Z}_{\geq 1}\) is minimal such that \(g(l) \geq 0\).
		\end{enumerate}
	\end{remark}
	
	\begin{example}
		Let us compute the factorization of \(C(m)\) into cluster variables using \Cref{algorithm} for
		\begin{align*}
			m = \frac{X_{q^{-2}}^2{X_{q^{-1}}}X_{t^{-1}}X_{qt}^2X_{q^2t^{-1}}X_{q^{3}t}} {X_{1}X_{q^2}}.
		\end{align*}
		We use the notation of \Cref{algorithm}.
		\begin{enumerate}
			\item Apply the algorithm for \(C(m)\): the minimal \(k\) with \(\nu_{k,0} < 0\) is \(k=0\). The maximal \(l < k\) with \(\nu_{l,0} >0\) is \(l= -1\). We factor 
			\begin{align*}
				C(m) = C(m')\cdot [N^+_{1}(1)] \qquad \text{ with } \qquad m' = \frac{X_{q^{-2}}^2X_{qt}X_{q^2t^{-1}}X_{q^{3}t}} {X_{q^2}}.
			\end{align*}
			\item Apply the algorithm for \(C(m')\): the minimal \(k\) with \(\nu_{k,0} < 0\) is \(k=2\). The maximal \(l < k\) with \(\nu_{l,0} > 0\) is \(l = -2\). We factor
			\begin{align*}
				C(m') = C(m'')\cdot [N^+_{4}(q^{2})] \qquad \text{ with } \qquad m'' = {X_{q^{-2}}X_{qt}}.
			\end{align*}
			\item Apply the algorithm for \(C(m'')\): since \(\poles(m'') = \emptyset\), the factorization is obviously
			\begin{align*}
				C(m'') = [N^+_0(q^{-2})]\cdot[N^+_0(qt)].
			\end{align*}
		\end{enumerate}
		We notice that the algorithm stopped after \(3 = \mulpoles(m) + 1\) steps, and we obtained
		\begin{align*}
			C(m) = [N^+_0(q^{-2})]\cdot[N^+_0(qt)]\cdot[N^+_{4}(q^{2})]\cdot [N^+_{1}(1)].
		\end{align*}
	\end{example}
	
	\begin{definition}\label{rank-def}
		Let \(C(m)\) be a cluster monomial, and let \(C(m)=C(m')C(m'')\) be its unique factorization such that \(C(m')\) is a cluster monomial in only initial cluster variables, and \(C(m'')\) is a cluster monomial in only non-initial cluster variables. Then \(C(m'') = \prod_{i=1}^{n} [N^+_{l_i}(q^{k_i})]\), for some \(l_1,...,l_n \in \mathbb{Z}_{\geq 1}\) and \(k_1,...,k_n \in \mathbb{Z}\). We also let \(k \in \mathbb{Z}\) be minimal such that \(q^k \in \roots(m)\). \par
		We define the rank of \(C(m)\) to be \(\sum_{i=1}^n l_i \in \mathbb{Z}_{\geq 0 }\). \par
		We also define the mass of \(C(m)\) to be \(\sum_{i=1}^n (k_i-k) \in \mathbb{Z}_{\geq 0}\). 
	\end{definition}
	
	Clearly, a cluster monomial has rank \(0\) if and only if it has mass \(0\) if and only if it is a monomial in only initial cluster variables. \cite[Proposition 4.17]{FJMM} then implies that cluster monomials with rank \(0\) are classes of simple modules, see also \Cref{section ft modules}. In order to conclude the proof of \Cref{categorification}, we need to show that cluster monomials are classes of simple modules. The notions of mass and rank will play an important role in the course of that proof. 
	\begin{lemma}\label{mass-calculation}
		Let \(\bar{m} \in \mathcal{M}_1\) be a balanced monomial, \(k_1 \in \mathbb{Z}\), and \(l_1 \in \mathbb{Z}_{\geq 1}\) be such that \(C(\bar{m}) \cdot [N^+_{l_1}(q^{k_1})]\) is a cluster monomial. Let \(\mu\) denote the mass of \(C(\bar{m}) \cdot [N^+_{l_1}(q^{k_1})]\). \par
		Suppose \(l_2 \in \mathbb{Z}_{\geq 1}\) and \(k_2, k' \in \mathbb{Z}\) are such that \(C(\bar{m}) \cdot[M^+(q^{k'})] \cdot [N^+_{l_2}(q^{k_2})]\) is also a cluster monomial, with \(k_2-l_2 \geq k_1 -l_1\) and \(k' \geq k_1-l_1\).
		\begin{enumerate}
			\item The mass of \(C(\bar{m})\cdot[M^+(q^{k'})]\) is strictly smaller than \(\mu\).
			\item If \(k_2 < k_1\) then the mass of \(C(\bar{m})\cdot[M^+(q^{k'})]\cdot[N^+_{l_2}(q^{k_2})]\) is strictly smaller than \(\mu\).
			\item If \(k_2 = k_1\) then the mass of \(C(\bar{m})\cdot[M^+(q^{k'})]\cdot[N^+_{l_2}(q^{k_2})]\) is at most \(\mu\).
		\end{enumerate}
	\end{lemma}
	\begin{proof}
		Let \(\bar{k}\in \mathbb{Z}\) be minimal such that \(q^{\bar{k}} \in \roots(\bar{m})\), and let \(k = \min(\bar{k}, k_1-l_1)\), so that \(k\) is used in \Cref{rank-def} to compute the mass of \(C(\bar{m}) \cdot [N^+_{l_1}(q^{k_1})]\).
		\begin{enumerate}[leftmargin=*]
			\item Since \(k' \geq k_1-l_1\), we know that \(k' \geq k\). In particular, the mass of \(C(\bar{m})\cdot[M^+(q^{k'})]\) is at most \(\mu - (k_1-k)\), which is strictly smaller than \(\mu\). 
			\item Since \(k',k_2-l_2 \geq k_1-l_1\), the mass of \(C(\bar{m})\cdot[M^+(q^{k'})]\cdot[N^+_{l_2}(q^{k_2})]\) is at most \(\mu - (k_1-k) + (k_2-k)\), which is strictly smaller than \(\mu\), since \(k_2 < k_1\).
			\item The same argument from before holds, so the mass of \(C(\bar{m})\cdot[M^+(q^{k'})]\cdot[N^+_{l_2}(q^{k_2})]\) is at most \(\mu - (k_1-k) + (k_2-k)\), which is no greater than \(\mu\). \qedhere
		\end{enumerate}
	\end{proof}
	
	We will use the following simple computation in the course of the proof of \Cref{categorification}.
	
	\begin{example}\label{example-exchange}
		Let us consider the cluster variable \([N^+_l(q^k)]\), with \(l \geq 2\). Then by \Cref{string-formula}, for any \(k-l + 1 < h < k\) we have
		\begin{align*}
			[N^+_l(q^k)][M^+(q^h)] =
			[M^+(q^{k-l})][N^+_{k-h}(q^k)]F_1 +  [M^+(q^{k+1})][N^+_{l-k+h-1}(q^{h-1})]F_2
		\end{align*}
		where \(F_1\) and \(F_2\) are cluster monomials in only frozen variables. 
		For \(h = k\) we have 
		\begin{align*}
			[N^+_l(q^k)][M^+(q^h)] =
			[M^+(q^{k-l})]F_1 +  [M^+(q^{k+1})][N^+_{l-k+h-1}(q^{h-1})]F_2,
		\end{align*}
		and for \(h = k-l+1\) we have 
		\begin{align*}
			[N^+_l(q^k)][M^+(q^h)] =
			[M^+(q^{k-l})][N^+_{k-h}(q^k)]F_1 +  [M^+(q^{k+1})]F_2,
		\end{align*}
		again, where \(F_1\) and \(F_2\) are cluster monomials in only frozen variables. This can also be understood in terms of arc combinatorics. We may omit the factors \(F_1\) and \(F_2\) and then say that the equality holds up to an error in the frozen cluster variables.
		If \(l = 1\) and \(h = k\), we then have
		\begin{align*}
			[N_l^+(q^k)][M^+(q^h)] =
			[M^+(q^{k-l})] + [M^+(q^{k+1})]
		\end{align*}
		up to frozen cluster variables, which is nothing but \Cref{first step}.
	\end{example}
	
	Before showing that cluster monomials are classes of simple modules, let us briefly explain the idea of the proof. Since we work in type \(A\), it is relatively easy to control the cluster combinatorics. In particular, for every cluster monomial \(C(m)\) of non-zero mass, we can find an initial cluster variable \(C(X_{q^a})\) such that \(C(m)C(X_{q^a})\) is a sum of exactly two cluster monomials \(C(m_1)+C(m_2)\), and we use the explicit computation of \Cref{example-exchange} to express them.\par
	\Cref{mass-calculation} then tells us that the mass of these cluster monomials is at most that of \(C(m)\). When the masses coincide, it is easy to show that the rank decreases. Thus by induction on the lexicographic order on pairs of mass and rank, we show that \(C(m_1)\) and \(C(m_2)\) are simple. \par
	Now this implies that, if \(C(m)\) is not simple, it decomposes as a sum of exactly two explicit simple modules. A careful analysis, which uses \Cref{lower bound} and \Cref{algorithm}, shows this is impossible. \par
	We emphasize that the idea of the proof relies on the type \(A\) combinatorics of the cluster structure, and on the fact that the cluster monomials in the initial seed are classes of simple modules. See also \Cref{example of main proof} for concrete examples.
	
	\begin{proposition}\label{simplicity}
		Any cluster monomial is a class of a simple module. 
	\end{proposition}
	
	\begin{proof}
		We prove the statement by induction on pairs \((\mu,r)\) of mass and rank, using the lexicographic order on \(\mathbb{Z}_{\geq 0 }\times \mathbb{Z}_{\geq 0}\). If \(m\) is a balanced monomial such that \(C(m)\) has mass \(0\), then \(C(m)\) is a product of classes of simple \(1\)-finite modules, and is hence simple by the discussion after \Cref{rank-def}. This establishes the base case for the induction. \par 
		Now let \(m\) be a balanced monomial such that \(C(m)\) is a cluster monomial with non-zero mass \(\mu\), and let \(r\) be its rank. By the induction hypothesis, a cluster monomial \(C(\tilde{m})\) with mass \(\tilde{\mu}\) and rank \(\tilde{r}\) is simple if one of the following holds:
		\begin{enumerate}
			\item \(\tilde{\mu} < \mu\),
			\item \(\tilde{\mu} = \mu\) and \(\tilde{r} < r\).
		\end{enumerate}
		As in \Cref{rank-def}, we let \(C(m) = C(m')C(m'')\) be the factorization such that \(C(m')\) is a cluster monomial in only initial cluster variables, and \(C(m'')\) is a cluster monomial in only non-initial cluster variables. We write \(C(m'') = \prod_{i=1}^{n} [N^+_{l_i}(q^{k_i})]\), where \(l_1,...,l_n \in \mathbb{Z}_{\geq 1}\) and \(k_1,...,k_n \in \mathbb{Z}\). We order the \(k_i\)'s such that \(k_1 \geq ... \geq k_n\), and the \(l_i\)'s such that \(l_i \geq l_{i+1}\) if \(k_i = k_{i+1}\). Let also \(k \in \mathbb{Z}\) be minimal such that \(q^k \in \roots(m)\). Then by definition \(r = \sum_{i=1}^n l_i\) and \(\mu = \sum_{i=1}^n (k_i - k)\). \par
		Let \(\bar{m}\) be the appropriate monomial such that \(C(m) = C(\bar{m})\cdot[N^+_{l_1}(q^{k_1})]\). We need to separate our proof in two cases:
		\begin{enumerate}
			\item If \(k_1 = k_i\) then \(l_1 = l_i\) (see \Cref{case1}). 
			\item There exists \(1<i\leq n\) such that \(k_1 = k_i\) and \(l_1 \neq l_i\) (see \Cref{case2}). 
		\end{enumerate}
		\underline{Case 1}: We know that \([L(m)] \ll C(m)\). Since \(q^{k_1} \in \poles(m)\), we can apply \Cref{lower bound} to obtain 
		\begin{align*}
			[L(mX_{q^{k_1}})]+ [L(mA^{-1}_{q^{k_1}}X_{q^{k_1}})]\ll [L(m)][L(X_{q^{k_1}})].
		\end{align*}
		However, using \Cref{example-exchange}, we also see that
		\begin{align*}
			C(m)[L(X_{q^{k_1}})] = C(\bar{m})[M^+(q^{k_1-l_1})] +  C(\bar{m})[M^+(q^{k_1+1})][N^+_{l_1-1}(q^{k_1-1})] 
		\end{align*}
		or 
		\begin{align*}
			C(m)[L(X_{q^{k_1}})] = C(\bar{m})[M^+(q^{k_1-l_1})] +  C(\bar{m})[M^+(q^{k_1+1})]
		\end{align*}
		up to an error in the frozen cluster variables. Since frozen cluster variables do not alter the rank or the mass, it will not be important to keep track of them. The summands on the right hand side are cluster monomials, by the assumptions of this case. By \Cref{mass-calculation}, the masses of \(C(\bar{m})[M^+(q^{k_1-l_1})]\), \(C(\bar{m})[M^+(q^{k_1+1})][N^+_{l_1-1}(q^{k_1-1})]\), and \(C(\bar{m})[M^+(q^{k_1+1})]\) are strictly smaller than \(\mu\). So by induction they are classes of simple modules. Therefore \(C(m)[L(X_{q^{k_1}})]\) is a sum of exactly two classes of simple modules. \par
		From \Cref{simples are almost clusters}, we deduce that \(C(m)[L(X_{q^{k_1}})] = [L(m)][L(X_{q^{k_1}})]\), and the equality \(C(m) = [L(m)]\) follows (since by \Cref{integral}, the Grothendieck ring \(K_0(\mathcal{C}_1)\) is an integral domain).
		
		\begin{figure}[ht]
			\begin{center}
				\def\svgwidth{0.73\textwidth}
				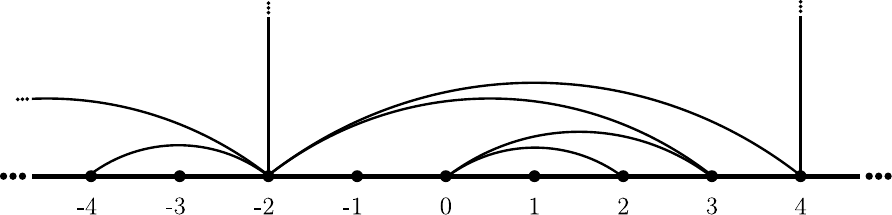
			\end{center}
			\caption{A configuration of arcs in \(\mathcal{S}\) corresponding to a cluster monomial in case 1, since the right end of the rightmost arc supports only arcs of the same length. Here \(k_1 = 3\) and \(l_1 = 5\).}
			\label{case1}
		\end{figure}
		
		\FloatBarrier
		
		\noindent \underline{Case 2}: By the assumption in this case, we must have \(1< l_1\). Let \(1 < a \leq n\) be minimal such that \(l_a \neq l_1\). Set \(h = k_1 - l_a\), then \(h < k_1\) and necessarily \(q^h \in \roots(m)\). Considering arc configurations (see \Cref{case2}), from \Cref{example-exchange}, we see that if \(l_1-l_a \neq 1\), then
		\begin{align*}
			C(m)C(X_{q^{h}}) =  C(\bar{m})[M^+(q^{k_1-l_1})][N^+_{l_a}(q^{k_1})] +C(\bar{m})[M^+(q^{k_1+1})][N^+_{l_1-l_a-1}(q^{h-1})],
		\end{align*}
		and otherwise
		\begin{align*}
			C(m)C(X_{q^{h}}) =  C(\bar{m})[M^+(q^{k_1-l_1})][N^+_{l_a}(q^{k_1})] +C(\bar{m})[M^+(q^{k_1+1})],
		\end{align*}
		up to an error in the frozen cluster variables. As before, the terms on the right are cluster monomials, by the assumptions of this case. \par
		By \Cref{mass-calculation}, the mass of \(C(\bar{m})[M^+(q^{k_1-l_1})][N^+_{l_a}(q^{k_1})]\) is at most \(\mu\), and its rank is \(r - l_1 + l_a<r\). By induction, it is a class of a simple module. Similarly, by \Cref{mass-calculation}, the masses of \(C(\bar{m})[M^+(q^{k_1+1})][N^+_{l_1-l_a-1}(q^{h-1})]\) and \(C(\bar{m})[M^+(q^{k_1+1})]\) are strictly smaller than \(\mu\). So these are classes of simple modules as well. \par
		Therefore, if \(C(m)\) is not simple, it must decompose as \([L(m)] + [L(m\frac{X_{q^{k_1}}X_{q^{k_1+1}}}{X_{q^{h}}X_{q^{h-1}}} f)]\), where \(f\) is a monomial in \(X_{q^at^b}\) with \(b \in \{-1,1\}\), such that
		\begin{align}\label{cmonomial1}
			[L(m\frac{X_{q^{k_1}}X_{q^{k_1+1}}}{X_{q^{h}}X_{q^{h-1}}} f)]\cdot C(X_{q^{h}}) = C(\bar{m})[M^+(q^{k_1+1})][N^+_{l_1-l_a-1}(q^{h-1})],
		\end{align}
		if \(l_1-l_a \neq 1\), and otherwise
		\begin{align}\label{cmonomial2}
			[L(m\frac{X_{q^{k_1}}X_{q^{k_1+1}}}{X_{q^{h}}X_{q^{h-1}}} f)]\cdot C(X_{q^{h}}) = C(\bar{m})[M^+(q^{k_1+1})],
		\end{align}
		up to frozen cluster variables. In particular, the monomial \(m\frac{X_{q^{k_1}}X_{q^{k_1+1}}}{X_{q^{h}}X_{q^{h-1}}} f\) must be balanced. The mass of the cluster monomial  \(C(m\frac{X_{q^{k_1}}X_{q^{k_1+1}}}{X_{q^{h}}X_{q^{h-1}}} f)\) is at most \(\mu - k_1 + (h-1) < \mu\), by the assumptions of this case. So by induction \(C(m\frac{X_{q^{k_1}}X_{q^{k_1+1}}}{X_{q^{h}}X_{q^{h-1}}} f) = [L(m\frac{X_{q^{k_1}}X_{q^{k_1+1}}}{X_{q^{h}}X_{q^{h-1}}} f)]\). \par
		Therefore, each of \eqref{cmonomial1} and \eqref{cmonomial2} implies that \(C(m\frac{X_{q^{k_1}}X_{q^{k_1+1}}}{X_{q^{h}}X_{q^{h-1}}}f)\cdot C(X_{q^h})\) is a cluster monomial. But from \Cref{algorithm}, we obtain that the cluster monomial \(C(m\frac{X_{q^{k_1}}X_{q^{k_1+1}}}{X_{q^{h}}X_{q^{h-1}}}f)\) contains a factor \([N^+_{l}(q^{k_1})]\) for some \(l \geq l_1\) in its factorization into cluster variables. Indeed, we consider the functions \(g(s) = \sum_{i=0}^s \ord_{q^{k_1-i}}(m)\) and \(\tilde{g}(s) = \sum_{i=0}^s \ord_{q^{k_1-i}}(m\frac{X_{q^{k_1}}X_{q^{k_1+1}}}{X_{q^{h}}X_{q^{h-1}}}f)\). By the assumption of this case and following \Cref{reinterpretation}, we know that \(g(s) < 0\) for all \(s < l_1\). We also know that \(g(s) < g(l_a) < 0\) for any \(s < l_a\). Therefore \(\tilde{g}(s) = g(s) + 1 < 0\) for all \(s < l_a\), and \(\tilde{g}(s) \leq g(s) < 0\) for all \(l_a \leq s < l_1\). Again by \Cref{reinterpretation}, we see that \(C(m\frac{X_{q^{k_1}}X_{q^{k_1+1}}}{X_{q^{h}}X_{q^{h-1}}}f)\) contains a factor \([N^+_{l}(q^{k_1})]\) for some \(l \geq l_1\). \par		
		The cluster variables \([N^+_{l}(q^{k_1})]\) and \(C(X_{q^h})\) do not belong to the same cluster, and thus \(C(m\frac{X_{q^{k_1}}X_{q^{k_1+1}}}{X_{q^{h}}X_{q^{h-1}}}f)\cdot C(X_{q^h})\) is not a cluster monomial (see also \Cref{type-A-magic}). This is a contradiction.
		
		\begin{figure}[ht]
			\begin{center}
				\def\svgwidth{0.73\textwidth}
				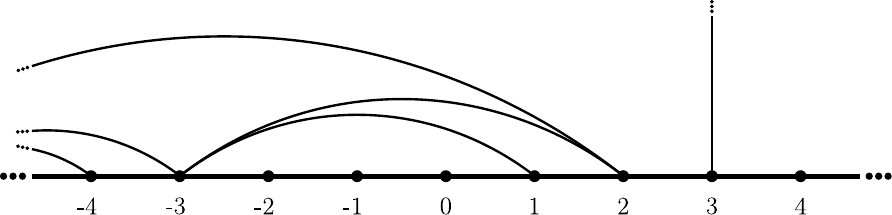
			\end{center}
			\caption{A configuration of arcs in \(\mathcal{S}\) corresponding to a cluster monomial in case \(2\), since the right end of the rightmost arc supports arcs of different lengths. Here \(a = 2\) and \(h = -3\).}
			\label{case2}
		\end{figure}

		\FloatBarrier
			
		Overall, we have shown that \(C(m)\) is a class of a simple module, which concludes our proof.
	\end{proof}	
	
	\begin{example}\label{example of main proof}
		Let us demonstrate both cases of the proof on explicit non-trivial examples. \par
		Let us consider the cluster variable \([N^+_1(1)]\), and let us show that its square is simple. The cluster monomial \([N^+_1(1)]^2\), which fits in case \(1\) of the proof, has mass \(2\). From \Cref{example-exchange} we know that 
		\begin{align*}
			[N^+_1(1)][M^+(1)] = [M^+(q^{-1})]+[M^+(q)]
		\end{align*}
		up to frozen cluster variables. Therefore
		\begin{align*}
			[N^+_1(1)]^2[M^+(1)] = [N^+_1(1)][M^+(q^{-1})] + [N^+_1(1)][M^+(q)],
		\end{align*}
		up to frozen cluster variables. The two summands on the right are cluster monomials with mass \(1\), and are, by induction, simple. Let \(m\) be the highest monomial of \([N^+_1(1)]^2\) and consider the simple module \(L(m)\). Applying \Cref{lower bound}, we obtain
		\begin{align*}
			[L(mX_{1})] + [L(mX_{1}A_1^{-1})] \ll [L(m)][M^+(1)].
		\end{align*}
		From \Cref{simples are almost clusters} we have \([L(m)] \ll [N^+_1(1)]^2\), thus
		\begin{align*}
			[L(mX_{1})] + [L(mX_{1}A_1^{-1})] \ll [N^+_1(1)]^2[M^+(1)].
		\end{align*}
		But since \([N^+_1(1)]^2[M^+(1)]\) is a sum of exactly two classes of simple modules, we have the equality
		\begin{align*}
			[L(mX_{1})] + [L(mX_{1}A_1^{-1})] = [N^+_1(1)]^2[M^+(1)],
		\end{align*} 
		which implies \([N^+_1(1)]^2[M^+(1)] = [L(m)][M^+(1)]\). Therefore \([N^+_1(1)]^2 = [L(m)]\), since \(K_0(\mathcal{C}_1)\) is an integral domain (see \Cref{integral}). \par
		Now consider the cluster monomial \([M^+(q^{-2})][N^+_1(1)][N^+_2(1)]\), which fits in case \(2\) of the proof, and has mass \(4\) and rank \(3\). From \Cref{example-exchange} and \Cref{string-formula} we know that
		\begin{align*}
			[N^+_2(1)][M^+(q^{-1})] = [M^+(q^{-2})][N^+_{1}(1)] + [M^+(q)]
		\end{align*}
		up to frozen cluster variables. Therefore, up to frozen cluster variables,
		\begin{align*}
			[M^+(q^{-2})][N^+_1(1)][N^+_2(1)][M^+(q^{-1})] = [M^+(q^{-2})]^2[N^+_{1}(1)]^2 + [M^+(q^{-2})][N^+_1(1)][M^+(q)].
		\end{align*}
		The two summands on the right are again cluster monomials. The first has mass \(4\) and rank \(2\), and the second has mass \(2\). By induction, they are simple. If \([M^+(q^{-2})][N^+_1(1)][N^+_2(1)]\) is not simple, it must therefore contain as a summand the class \([L(\frac{X_qX_{q^{-2}} X_{t^{-1}}X_{qt}}{X_1}f)]\), where \(f\) is a monomial in \(X_{q^at^b}\) with \(b \in \{-1,1\}\), and it must satisfy
		\begin{align}\label{example-product}
			[L(\frac{X_qX_{q^{-2}} X_{t^{-1}}X_{qt}}{X_1}f)]\cdot [M^+(q^{-1})] = [M^+(q^{-2})][N^+_1(1)][M^+(q)].
		\end{align}
		The mass of the cluster monomial \(C(\frac{X_qX_{q^{-2}} X_{t^{-1}}X_{qt}}{X_1}f)\) is \(2\), so by induction it is simple and we have an equality
		\begin{align*}
			C(\frac{X_qX_{q^{-2}} X_{t^{-1}}X_{qt}}{X_1}f) = [L(\frac{X_qX_{q^{-2}} X_{t^{-1}}X_{qt}}{X_1}f)].
		\end{align*}
		We can compute 
		\begin{align*}
			C(\frac{X_qX_{q^{-2}} X_{t^{-1}}X_{qt}}{X_1}f) = C(f)[M^+(q)][N^+_2(1)].
		\end{align*}
		But \([N^+_2(1)]\) and \([M^+(q^{-1})]\) are not compatible cluster variables, and therefore the product \(C(\frac{X_qX_{q^{-2}} X_{t^{-1}}X_{qt}}{X_1}f)\cdot[M^+(q^{-1})]\) is not a cluster monomial. This is incompatible with \eqref{example-product}. We can conclude that \([M^+(q^{-2})][N^+_1(1)][N^+_2(1)]\) is indeed simple.
	\end{example}
	
	\begin{proof}[Proof of \Cref{categorification}]
		By \Cref{cluster homorphism}, there exists an injective ring homomorphism \(\theta : \mathcal{A} \rightarrow K_0(\mathcal{C}_1)\) which sends \(Y_{(a,b)}\) to \([M^+(q^at^b)]\) for all \(a \in \mathbb{Z}\) and \(b \in \{-1,0,1\}\). By \Cref{simples are almost clusters} and \Cref{simplicity}, every simple module in \(\mathcal{C}_1\) is contained in the image of \(\theta\), hence \(\theta\) is an isomorphism. \par
		Again by \Cref{simplicity}, every cluster monomial is a class of a simple module in \(\mathcal{C}_1\). Together with \Cref{simples are almost clusters} we also obtain that every class of a simple module in \(\mathcal{C}_1\) is in fact a cluster monomial. 
	\end{proof}
	
	\begin{remark}\label{general C1}
		The category \(\mathcal{C}_1\) depends on a specific choice of spectral parameter \(u=1\) and parameter \(q=q_3\). More generally, fixing \(u \in \mathbb{C}^\times\) and \(i \in \{1,2,3\}\), we can define the set \(\mathcal{M}_1(u,i)\) of all monomials \(m\) with \(\poles(m) \subseteq uq_i^\mathbb{Z}\) and \(\roots(m) \subseteq \bigcup_{j \in \{1,2,3\}} u q_i^\mathbb{Z}q_j\). We can then define the category \(\mathcal{C}_1(u,i)\) as the full subcategory of \(\OZfin(u)\) consisting of modules with composition factors isomorphic to degree shifts of \(L(m)\) with \(m \in \mathcal{M}_1(u,i)\). In this notation, \(\mathcal{C}_1 = \mathcal{C}_1(1,3)\). \par
		By the symmetry of \(\pBorel\) with respect to \(q_1,q_2,q_3\), all the results of \Cref{section skeleton} and \Cref{section categorification} apply to \(\mathcal{C}_1(u,i)\), yielding a family of categories which serve as a monoidal categorification of the cluster algebra \(\mathcal{A}\). In particular, the category \(\mathcal{C}_1(q^at^b, i)\) categorifies the cluster algebra corresponding to the \(A_\infty\) type subquiver of \(\Gamma_\infty\) passing through the vertex \((a,b)\) in direction \(i\). 
	\end{remark}
	
	\section{The graded case}\label{section graded}
	
	We wish to show that by adjusting the quiver \(\Gamma_1\) of the previous section, we can promote \Cref{categorification} to the graded setting. This will establish \Cref{intro graded cat}, which is \Cref{graded categorification} of this section. \par
	
		\begin{figure}[ht]
		\begin{center}
			\begin{tikzcd}
				\cdots & {\fbox{(-1,1)}} & {\fbox{(0,1)}} & {\fbox{(1,1)}} & {\fbox{(2,1)}} & \cdots & \\
				\cdots & {(-1,0)} & {(0,0)} & {(1,0)} & {(2,0)} & \cdots & {\fbox{\(\infty\)}} \\
				\cdots & {\fbox{(-1,-1)}} & {\fbox{(0,-1)}} & {\fbox{(1,-1)}} & {\fbox{(2,-1)}} & \cdots
				\arrow[from=1-2, to=2-1]
				\arrow[from=1-3, to=2-2]
				\arrow[from=1-4, to=2-3]
				\arrow[from=1-5, to=2-4]
				\arrow[from=1-6, to=2-5]
				\arrow[from=2-1, to=2-2]
				\arrow[from=2-2, to=1-2]
				\arrow[from=2-2, to=2-3]
				\arrow[bend right = 16, from=2-2, to=2-7]
				\arrow[from=2-2, to=3-1]
				\arrow[from=2-3, to=1-3]
				\arrow[from=2-3, to=2-4]
				\arrow[bend right = 12, from=2-3, to=2-7]
				\arrow[from=2-3, to=3-2]
				\arrow[from=2-4, to=1-4]
				\arrow[from=2-4, to=2-5]
				\arrow[bend right = 8, from=2-4, to=2-7]
				\arrow[from=2-4, to=3-3]
				\arrow[from=2-5, to=1-5]
				\arrow[from=2-5, to=2-6]
				\arrow[bend right = 4, from=2-5, to=2-7]
				\arrow[from=2-5, to=3-4]
				\arrow[from=2-6, to=3-5]
				\arrow[from=3-2, to=2-2]
				\arrow[from=3-3, to=2-3]
				\arrow[from=3-4, to=2-4]
				\arrow[from=3-5, to=2-5]
			\end{tikzcd}
		\end{center}
		\caption{The quiver $\Gamma_1^\vee$, the square vertices are frozen.}\label{cone quiver}
	\end{figure}
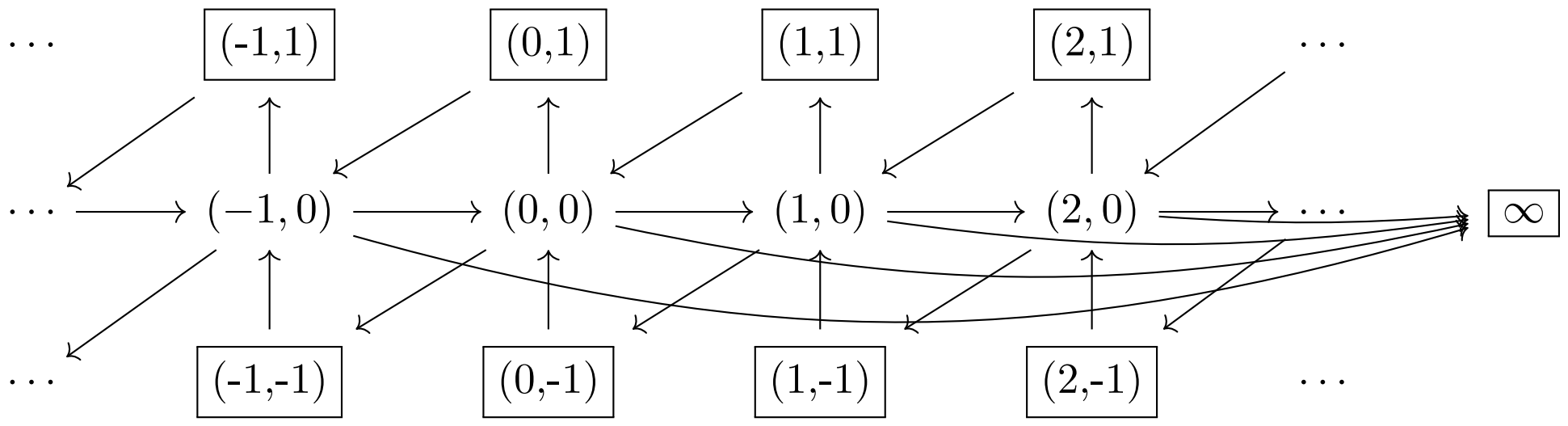
	
	Explicitly, let \(\Gamma_1^\vee\) be the quiver obtained from \(\Gamma_1\) by adding a frozen vertex which we denote by \(\infty\), and by adding an arrow from any mutable vertex \((a,0)\) for \(a \in \mathbb{Z}\) to the new vertex \(\infty\), see \Cref{cone quiver}. We think of it as a cone under the quiver \(\Gamma_1\), hence the notation. \par
	We associate to the vertex \((a,b)\) the formal variable \(Y_{(a,b)}^\vee\) and to the vertex \(\infty\) we associate the formal variable \(Y_{\dv^{-1}}^\vee\). Let \(\mathcal{A}^\vee\) be the associated cluster algebra over \(\mathbb{Z}\), with the frozen variable \(Y_{\dv^{-1}}^\vee\) invertible.
	
	\begin{example}\label{first step graded mutation}
	Let us compute the cluster variable \(C\) of \(\mathcal{A}^\vee\) obtained by mutating at the vertex \((a,0)\) for \(a \in \mathbb{Z}\).  
	\begin{align*}
		C\cdot Y_{(a,0)}^\vee = Y_{(a-1,0)}^\vee \cdot Y_{(a,-1)}^\vee \cdot Y_{(a+1,1)}^\vee + Y_{\dv^{-1}}^\vee \cdot Y_{(a+1,0)}^\vee \cdot Y_{(a,1)}^\vee \cdot Y_{(a-1,-1)}^\vee.
	\end{align*}
	If we continue now by mutating at \(Y_{(a+1,0)}^\vee\), we obtain the cluster variable \(C'\) which satisfies
	\begin{align*}
		C'\cdot Y_{(a+1,0)}^\vee = Y_{(a-1,0)}^\vee\cdot Y_{(a+1,-1)}^\vee\cdot Y_{(a+2,1)}^\vee + Y_{\dv^{-1}}^\vee\cdot C \cdot Y_{(a+2,0)}^\vee.
	\end{align*}
	Notice the resemblance to \Cref{first step} and to \Cref{exchange-relations}.
	\end{example}
	
	\begin{lemma}\label{graded cluster homomorphism}
		There is an injective ring homomorphism \(\theta^\vee : \mathcal{A}^\vee \rightarrow K_0^\mathbb{Z}(\mathcal{C}_1)\) sending \(Y^\vee_{\dv^{-1}}\) to \(\dv^{-1} = [\dv^{-1}L(1)]\) and \(Y_{(a,b)}^\vee\) to \([M^+(q^at^b)]\) for all \(a\in\mathbb{Z}\) and \(b \in \{-1,0,1\}\). It sends the cluster variables to classes of simple modules. 
	\end{lemma}
	\begin{proof}
		The idea is basically the same as that of \Cref{section categorification}. The key observation is that mutating along \((a,0)\),\((a+1,0)\),...,\((a+n,0)\) for some \(a \in \mathbb{Z}\) and \(n \in \mathbb{Z}_{\geq 0}\) produces predictable and computable exchange relations which are easily verified to coincide with the relations in \Cref{exchange-relations}, see \Cref{first step graded mutation}. \par
		Concretely, we embed \(\mathcal{A}^\vee\) in the ring \(\mathcal{L}^\vee \coloneq \mathbb{Z}[\mlw][\dv,\dv^{-1}]\) by sending \(Y_{(a,b)}^\vee\) to \(X_{q^at^b}\) and \(Y_{\dv^{-1}}^\vee\) to \(\dv^{-1}\). We can also view \(K_0^\mathbb{Z}(\mathcal{C}_1)\) as a subring of \(\mathcal{L}^\vee\) through the injective homomorphism \(\ftqc\). \par
		By direct verification, the cluster variable obtained by mutating along \((a,0)\),...,\((a+n,0)\) is exactly \(\ftqc(N^+_{n+1}(q^{a+n}))\).
	\end{proof}
	
	 We let \(\mathrm{sp}:\mathcal{A}^\vee \rightarrow \mathcal{A}\) be the surjective algebra homomorphism defined by specializing the invertible variable \(Y^\vee_{\dv^{-1}}\) to \(1\), that is, \(\mathrm{sp}(Y^\vee_{(a,b)}) = Y_{(a,b)}\) and \(\mathrm{sp}(Y^\vee_{\dv^{-1}}) = 1\). The homomorphism \(\mathrm{sp}\) induces a bijection between the cluster variables of \(\mathcal{A}^\vee\) and those of \(\mathcal{A}\). Moreover, two cluster variables \(C_1\) and \(C_2\) belong to the same cluster in \(\mathcal{A}^\vee\) if and only if \(\mathrm{sp}(C_1)\) and \(\mathrm{sp}(C_2)\) belong to the same cluster in \(\mathcal{A}\).  
	 
	 \begin{lemma}\label{cluster lifting}
	 	For any cluster monomial \(C\) in \(\mathcal{A}\) there exists a (non-unique) cluster monomial \(C^\vee\) in \(\mathcal{A}^\vee\) such that \(\mathrm{sp}(C^\vee)=C\).
	 \end{lemma}
	 \begin{proof}
	 	This follows at once from the preceding discussion.
	 \end{proof}
	
	The homomorphisms \(\theta^\vee\) and \(\mathrm{sp}\) fit together in the commutative diagram
	\begin{equation}\label{graded-ungraded}
		\begin{tikzcd}
			{\mathcal{A}^\vee} & {K_0^\mathbb{Z}(\mathcal{C}_1)} \\
			{\mathcal{A}} & {K_0(\mathcal{C}_1)}
			\arrow["{\theta^\vee}", from=1-1, to=1-2]
			\arrow["{\mathrm{sp}}"', two heads, from=1-1, to=2-1]
			\arrow["\pi", two heads, from=1-2, to=2-2]
			\arrow["\theta"', from=2-1, to=2-2]
		\end{tikzcd}
	\end{equation}
	where \(\pi\) is the canonical projection of \({K_0^\mathbb{Z}(\mathcal{C}_1)}\) onto \({K_0(\mathcal{C}_1)}\).
	
	We can now upgrade \Cref{categorification} to the graded setting.
	
	\begin{theorem}\label{graded categorification}
		The ring homomorphism \(\theta^\vee : \mathcal{A}^\vee \rightarrow K_0^\mathbb{Z}(\mathcal{C}_1)\) is in fact an isomorphism. \par
		Under this isomorphism:
		\begin{enumerate}
			\item Any cluster monomial is a class of a simple module in \(\mathcal{C}_1\).
			\item Any class of a simple module in \(\mathcal{C}_1\) is a cluster monomial. 
		\end{enumerate}
	\end{theorem}
	
	\begin{proof}
		Let \(\dv^{k} L(m)\) be a simple module in \(\mathcal{C}_1\) and consider its class \(\dv^{k}[L(m)]\) in \(K_0^\mathbb{Z}(\mathcal{C}_1)\). According to \Cref{categorification}, \(\theta^{-1}(\pi(\dv^k[L(m)]))\) is a cluster monomial. By \Cref{cluster lifting}, there exists a cluster monomial \(C^\vee\) in \(\mathcal{A}^\vee\) such that \(\mathrm{sp}(C^\vee) = \theta^{-1}(\pi([L(m)]))\). \par
		Since \(C^\vee\) is a product of cluster variables, \(\theta^\vee(C^\vee)\) is a product of classes of simple modules, by \Cref{graded cluster homomorphism}. By the commutativity of \eqref{graded-ungraded}, we see that \(\pi(\theta^\vee(C^\vee)) = \pi(\dv^k[L(m)])\). Overall, this implies \(\theta^\vee(C^\vee) = \dv^{k'} [L(m)]\) for some \(k' \in \mathbb{Z}\). In particular, \(C^\vee\cdot (Y_{\dv^{-1}}^{\vee})^{k'-k}\) is a cluster monomial whose image under \(\theta^\vee\) is \(\dv^k [L(m)]\). \par
		We deduce that \(\theta^\vee\) is surjective, hence an isomorphism. It also follows from the above argument that every class of a simple module in \(\mathcal{C}_1\) is a cluster monomial. \par
		Now let \(C^\vee\) be some cluster monomial in \(\mathcal{A}^\vee\), then \(\theta(\mathrm{sp}(C^\vee))\) is a class of a simple module in \(K_0(\mathcal{C}_1)\). By the commutativity of \eqref{graded-ungraded}, we have \(\theta^\vee(C^\vee) = \dv^k [L(m)]\) for some \(m \in \mathcal{M}_1\) and \(k \in \mathbb{Z}\). This concludes the proof.
	\end{proof}
	
	\begin{remark}\label{general C1 graded}
		Just as in \Cref{general C1}, the results of this section extend verbatim to the category \(\mathcal{C}_1(u,i)\). Consequently, for any \(u \in \mathbb{C}^\times\) and \(i \in \{1,2,3\}\), the category \(\mathcal{C}_1(u,i)\) is a monoidal categorification of the cluster algebra \(\mathcal{A}^\vee\).
	\end{remark}
	
	\section*{References}
	\emergencystretch=1em
	\printbibliography[heading=none]

	\bigskip
	\bigskip
	
	Lior Silberberg, \textsc{Université Paris Cité, Sorbonne Université, CNRS, IMJ-PRG, F-75013 Paris, France} \par
	\textit{E-mail address}: \texttt{lior.silberberg@imj-prg.fr}

\end{document}